\documentclass[11pt,a4paper]{amsart}
\usepackage{geometry}
\usepackage[sorting=none]{biblatex}
\usepackage{graphicx}%
\usepackage{multirow}%
\usepackage{amsmath,amssymb,amsfonts}%
\usepackage{amsthm}%
\usepackage{mathrsfs}%
\usepackage[title]{appendix}%
\usepackage{xcolor}%
\usepackage{textcomp}%
\usepackage{manyfoot}%
\usepackage{booktabs}%
\usepackage{algorithm}%
\usepackage{algorithmicx}%
\usepackage{algpseudocode}%
\usepackage{listings}%
\usepackage{enumitem}%
\usepackage{bm}%
\usepackage[showonlyrefs]{mathtools}%
\usepackage{xparse}
\usepackage{fix-cm}
\usepackage{scalerel}
\usepackage{stmaryrd}
\usepackage{etoolbox}

\usepackage{hyperref}
\hypersetup{
	colorlinks=true,
	linkcolor=red,
	filecolor=magenta,      
	urlcolor=blue
}

\mathtoolsset{showonlyrefs=true}
\numberwithin{equation}{section}

\newtheorem{theorem}{Theorem}%
\newtheorem{proposition}[theorem]{Proposition}%
\newtheorem{lemma}[theorem]{Lemma}%
\newtheorem{consequence}[theorem]{Consequence}%
\newtheorem{remark}{Remark}%

\newtheorem{definition}{Definition}%

\NewDocumentCommand \xrep{}        { \mathcal{R}                                                            }
\NewDocumentCommand \xR{O{d}}      { \mathbb{R} \def\xinput{#1} \def\xone{1} 
	                                 \ifx \xinput\xone  \else ^{#1} \fi                                     }
\NewDocumentCommand \xDiff{O{d}}   { \mathrm{Diff}\,(\xR[#1])                                               }
\NewDocumentCommand \xdiff{O{d}}   { \mathrm{Vect}\,(\xR[#1])                                               }
\NewDocumentCommand \xGL{sO{d}}    { \mathrm{GL} \IfBooleanT{#1}{^+} (#2,\mathbb{R})                        }
\NewDocumentCommand \xgl{O{d}}     { \mathfrak{gl} (#1,\mathbb{R})                                          }
\NewDocumentCommand \xV{}          { \mathcal{V}                                                            }
\NewDocumentCommand \xDD{}         { \mathscr{D}                                                            }

\NewDocumentCommand \xEE{}         { \mathscr{E}                                                            }
\NewDocumentCommand \xEB{}         { \mathscr{E}_{\hat{B}}                                                  }
\NewDocumentCommand \xRR{}         { \mathscr{R}                                                            }
\NewDocumentCommand \xLL{}         { \mathscr{L}                                                            }
\NewDocumentCommand \xMclass{soo}  { \IfValueTF{#3}{ 
		                                 \IfBooleanTF{#1}{ \overline{\mathfrak{M}} }{ \mathfrak{M} }
	                                 } { M }  \IfValueT{#2}{_{#2}}  \IfValueT{#3}{ [#3] }                   }

\NewDocumentCommand \xv{mso}       { \IfBooleanTF{#2} { \acute{\bm{#1}} } { \bm{#1} } 
	                                 \IfValueT{#3} { ^{{}_ {(#3)}} }                                        }

\NewDocumentCommand \xid{}         { \mathbf{id}                                                            }

\NewDocumentCommand \xT{o}         { \breve{\mathbf{T}} \IfValueT{#1}{ _{#1} }                              }
\NewDocumentCommand \xTT{o}        { \breve{\mathbf{T}}\strut 
	                                 \IfValueTF{#1}{ ^{#1} }{ ^\gamma }\!                                   }
\NewDocumentCommand \xTTT{oo}      { \breve{\mathbf{T}}\strut 
	                                 \IfValueTF{#1}{ ^{[#1]}_{#2} }{ ^{[\gamma]}_\xM }                      }

\NewDocumentCommand \xI{o}         { \breve{\mathbf{I}} \IfValueT{#1}{ _{#1} }                              }
\NewDocumentCommand \xItr{}        { \breve{\mathbf{I}}^\mathrm{tr}                                         }

\NewDocumentCommand \xO{}          { 0                                                                      }
\NewDocumentCommand \xE{}          { \hat{E}                                                                }

\NewDocumentCommand \xA{sommm}     { \IfValueTF{#2}{ \underset{{}^{(#2)}}{\hat{A}}{} }{ \hat{A} }
	                                 \IfBooleanT{#1}{ ^\prime }_{#3}\,_{#4}^{#5}{}                          }
                                 
\NewDocumentCommand \xAA{o}        { \hat{\mathcal{A}} \IfValueT{#1}{^{[#1]}}                               }

\NewDocumentCommand \xB{so}        { \IfValueTF{#2}{ \underset{{}^{(#2)}}{\hat{B}}{} }{ \hat{B} }
	                                 \IfBooleanT{#1}{ ^\prime{} }                                           }
\NewDocumentCommand \xJ{}          { \hat{J}                                                                }
\NewDocumentCommand \xC{}          { \hat{\mathcal{C}}                                                      }
\NewDocumentCommand \xS{}          { \hat{S}                                                                }
\NewDocumentCommand \xSS{}         { \hat{\mathcal{S}}                                                      }

\NewDocumentCommand \xK{}          { \hat{K}                                                                }
\NewDocumentCommand \xKK{o}        { \hat{K}\strut \IfValueTF{#1}{ ^{#1} }{ ^\gamma }\!                     }
\NewDocumentCommand \xKKK{soo}     { \hat{K}\strut 
	                                 \IfBooleanTF{#1}{ ^{ [\gamma] }_{ \hat{\mathcal{M}} } } 
	                                 {\IfValueTF{#2}{ ^{[{#2}]}_{#3} }{ ^{[\gamma]}_{\xM} }}                }

\NewDocumentCommand \xo{}          { 0                                                                      }
\NewDocumentCommand \xe{}          { {\hat{\text{\sffamily\itshape E}\hspace{+3pt}}\!}{}                    }
\NewDocumentCommand \xM{}          { {\hat{\text{\sffamily\itshape M}\hspace{+2.5pt}}\!}{}                  }
\NewDocumentCommand \xMM{}         { \hat{\mathcal{M}}                                                      }

\NewDocumentCommand \xMN{}         { {\hat{\text{\sffamily\itshape N}\hspace{+2.6pt}}\!}{}                  }
\NewDocumentCommand \xMH{}         { {\hat{\text{\sffamily\itshape H}\hspace{+2.6pt}}\!}{}                  }
\NewDocumentCommand \xMC{}         { {\hat{\text{\sffamily\itshape C}\hspace{+4.2pt}}\!\!}{}                }

\NewDocumentCommand \xML{}         { {\hat{\text{\sffamily\itshape L}\hspace{+1pt}}\!}{}                    }
\NewDocumentCommand \xMR{}         { {\hat{\text{\sffamily\itshape R}\hspace{+3pt}}\!}{}                    }
\NewDocumentCommand \xMF{}         { {\hat{\text{\sffamily\itshape F}\hspace{+3pt}}\!}{}                    }
\NewDocumentCommand \xU{}          { {\hat{\text{\sffamily\itshape U}\hspace{+3pt}}\!}{}                    }
\NewDocumentCommand \xMD{}         { {\hat{\text{\sffamily\itshape G}\hspace{+3pt}}\!}{}                    }

\NewDocumentCommand \xij{mmm}      { \,\stretchleftright{(}{#1\rule[-0.45em]{0pt}{1.45em}}{)} 
	                                 {\strut^{#2}}_{#3}\,                                                   }
\NewDocumentCommand \xji{mmm}      { \,\stretchleftright{(}{#1\rule[-0.45em]{0pt}{1.45em}}{)} 
	                                 {{}_{#2\strut}}^{#3}\,                                                 }

\NewDocumentCommand \xind{mmme{_^}} { \,\stretchleftright{[}{#1\rule[-0.45em]{0pt}{1.45em}}{]}\strut#2{#3}
	                                  \IfValueT{#4}{ _{\phantom{#3}\,#4} }
	                                  \IfValueT{#5}{ ^{\phantom{#3}\,#5} }                                  }

\NewDocumentCommand \xxij{d()omme{_^}} { 
	\IfValueT{#1} {  \,\stretchleftright{(}{#1\rule[-0.45em]{0pt}{1.45em}}{)}  }
	\IfValueT{#2} {  \,\stretchleftright{[}{#2\rule[-0.45em]{0pt}{1.45em}}{]}  }
	\strut#3{#4}    \IfValueT{#5}{ _{\phantom{#4}\,#5} }    \IfValueT{#6}{ ^{\phantom{#4}\,#6} }            }

\NewDocumentCommand \xg{}          { \mathrm{g}                                                             }
\NewDocumentCommand \xm{}          { \mathfrak{w}                                                           }
\NewDocumentCommand \xdd{mm}       { \frac{\partial #1}{\partial #2}                                        }
\NewDocumentCommand \xcomm{mm}     { \left[\, #1 \,,\, #2 \,\right]                                         }
\NewDocumentCommand \xintp{O{d}m}  { \def\xinput{#1} \def\xone{1} 
	                                 \ifx \xinput\xone { \int\frac{d#2}{2\pi}\: } 
	                                 \else { \int\frac{d#2}{(2\pi)^{#1}}\: } \fi                            }
\NewDocumentCommand \xtr{}         { \mathrm{tr}\,                                                          }

\title[Representations of the Lie algebra of the group $\mathrm{Diff}(\mathbb{R}^d)$, $d\geq 3$]{On the problem of constructing representations \\ of the Lie algebra of the diffeomorphism group \\ in the space $\mathbb{R}^d$, $d\geq 3$}
\author{Mikhail Gozman}
\address{Moscow Institute of Physics and Technology, Dolgoprudny, Russia}
\email{gozmanmi@gmail.com} 
\email{gozman.mi@phystech.edu}

\bibliography{Bibliography.bib}

\begin{document}
	
	
	
	\begin{abstract}
		
		
		A method to build Lie algebra representations of the diffeomorphism group in $\mathbb{R}^{d}$ (algebra $\mathrm{Vect}(\mathbb{R}^d)$) is proposed. The research focuses on a wide class of representations of algebra $\mathrm{Vect}(\mathbb{R}^d)$ for which the representation space is isomorphic to the space of functions $\mathrm{Fun}(\mathbb{R}^d,\mathbb{C}^\mathfrak{w})$ (we call them ``ordinary''). The space of these representations is constructed by analogy with the representation space the Poincar\'{e} group, according to which physical systems are transformed.
		
		The ordinary representations are completely defined by $d$ matrices (called structure matrices) of size $\mathfrak{w}\times\mathfrak{w}$ depending on two vectors in $\mathbb{R}^d$ and satisfying a certain system of functional equations. Thus, constructing ordinary representations involves determining the structure matrices.
		
		The main result is that if a representation of the algebra $\mathfrak{gl}(d,\mathbb{R})$ is given, the structure matrices can be obtained by solving a system of nonlinear algebraic equations. This system contains a finite number of equations only, and the number of variables is also finite (namely, $3d$ matrices of size $\mathfrak{w}\times\mathfrak{w}$).
		
		In order to prove this, a group $\mathcal{L}$ is introduced acting on the representation space $\mathcal{V}$ of the algebra $\mathrm{Vect}(\mathbb{R}^d)$. This group is the representation of the group $\widetilde{GL}{}^{+}(d,\mathbb{R})$ (a double-covering of the group $GL^{+}(d,\mathbb{R})$), and its acting is entirely determined by the representation of the algebra $\mathfrak{gl}(d,\mathbb{R})$. The transformations of the space $\mathcal{V}$ under the action of the group $\mathcal{L}$ allows to obtain some relations between structure matrices. As a result, the number of independent structure matrices turns out to be finite ($3d$). Besides, the functional equations also are reduced to each other by transformations of the group $\mathcal{L}$, and the number of independent equations also is finite. So, we obtain a finite system of equations for a finite number of variables.
		
		\bigskip
		
		
		\bigskip
		
		
	\end{abstract}

	\maketitle
	
	
	
	
	


\section{Introduction} \label{Sec01}
	
	Currently, the mathematical tools of theory of groups and their representations are widely used to describe fields and quantum systems. For a non-relativistic quantum system, the Hilbert space of states is a representation space of the Galilean group $\mathcal{G}$ or of some its extension $\widetilde{\mathcal{G}}$ (in this case $\mathcal{G} = \widetilde{\mathcal{G}}/\mathcal{N}$, where $\mathcal{N}$ is a normal subgroup such that the transformations of $\mathcal{N}$ do not affect the observables). For the relativistic quantum system or a field, it is a representation space of the Poincar\'{e} group $\mathcal{P}$ or some extension $\widetilde{\mathcal{P}}$. For example, an electromagnetic field is described by a vector potential function $A_\mu(x)$, $\mu\in\{0,\,\ldots,\,3\}$, $x = (ct, \mathbf{r}) \in\xR[4]$, and a relativistic Dirac electron is described by a 4-component bispinor wave function $\Psi_\xi(x)$, $\xi\in\{1,\,\ldots,\,4\}$. Under translations, these functions are transformed by the operators $\displaystyle \breve{\mathbf{T}}_a = \exp\left\{a^\mu\, \partial/\partial x^\mu\right\}$. Under Lorentz transformations, the field $A_\mu(x)$ transforms according to the representation of the group $\mathrm{SO}(3,1)$, and the function $\Psi_\xi(x)$ transforms according to the 4-dimensional representation of the group $\mathrm{SL}(2,\mathbb{C})$. Thus, the functions $A_\mu(x)$ form the representation space of the group $\mathcal{P}$, whereas the functions $\Psi_\xi(x)$ form the representation space of the group $\widetilde{\mathcal{P}}$, which is the covering for the group $\mathcal{P}$.
	
	In curved spacetime, unlike in flat spacetime, the groups $\mathcal{G}$ or $\mathcal{P}$ or their extensions are not sufficient to describe physical systems. Here, a broader group is required --- the group of diffeomorphisms $\xDiff$. The Hilbert space of states of a physical system is a representation space of the group $\xDiff$ or some its extension $\widetilde{\mathrm{Diff}}(\xR)$. This gives rise to interest in the representations of the group $\xDiff$ and its extensions.
	
	\bigskip
	
	The most obvious approach is to consider a system for which the description in flat spacetime is known, and to construct a generalization for the case of curved spacetime (that is, to lift the representation of the group $\mathcal{P}$ or $\widetilde{\mathcal{P}}$ to a representation of the group $\xDiff$ or $\widetilde{\mathrm{Diff}}(\xR)$). Along this path a significant progress has been made (see, for example, comprehensive reviews \cite{BirrellDavies1982,Ford1997,Hollands2014,ParkerToms2009}). However, the problem with this approach is that the generalization can be implemented in different ways. For example, tensor densities with different weights transform in the same way under Poincar\'{e} group transformations (as tensor fields), but differently under arbitrary diffeomorphisms. Therefore, by transition from the Poincar\'{e} group to the group of diffeomorphisms, a tensor field can be generalized to a tensor density of any weight.
	
	Another example is the function $\Psi_\xi(x)$ describing the relativistic electron. In most works it is assumed that under arbitrary diffeomorphisms this function transforms as a quartet of scalar functions, and it transforms as a bispinor (i. e. according to the 4-dimensional representation of the group $\mathrm{SL}(2,\mathbb{C})$) when the orthogonal frame is changed (see \cite{Fock1929,Kosmann1971,Gorbatsievich2003}). However, there are other generalization methods that lift the representation by which the function $\Psi_\xi(x)$ is transformed to an infinite-dimensional \cite{Neeman1977,Neeman1988,Moffat1988} or to a non-linear representation \cite{Bilyalov1998}.
	
	\bigskip
	
	Many researchers have studied the representations of the group of diffeomorphisms not in the context of physics, but as a purely mathematical problem. The research was concerned not only the space $\xR$, but also arbitrary manifolds.
	
	In most works, representations of the diffeomorphism group are constructed based on the theory of dynamical systems \cite{Kirillov1967}. A dynamical system is defined as a set $\Omega$ with a quasi-invariant measure $\mu$ given on it, on which a group of transformations $G$ is defined. The representation space consists of measurable functions defined on the set $\Omega$, and the representation (unitary) of the group $G$ is introduced as a group of operators acting on the space of such functions.
	
	So, P. C. Ismagilov applied this approach to construct reperesentations of the diffeomorphism group for a circle \cite{Ismagilov1971}, for compact manifolds \cite{Ismagilov1972a, Ismagilov1972b} and for the space $\mathbb{R}^n$ \cite{Ismagilov1975a, Ismagilov1975b}. In \cite{Ismagilov1971} the set $\Omega$ consisted of the convergent sequences of points on the circle, in \cite{Ismagilov1972a, Ismagilov1972b} it was the set of the closed subsets on the manifold (the measure was introduced on the $\sigma$-algebra of the closed sets), and in \cite{Ismagilov1975a, Ismagilov1975b} it was the set of countable subsets of $\mathbb{R}^n$ without finite limit points with the Poisson measure. A. M. Vershik, I. M. Gelfand and M. I. Graev \cite{Vershik1975} developed a theory of representations of the diffeomorphism group on smooth noncompact manifolds, using the Poisson measure on the space of locally finite subsets. 
	Later, the similar approach was used by Takeshi Hirai to construct representations of the diffeomorphism group on a non-compact manifold \cite{Hirai1993}.
	
	Besides, there exist some other approaches. In works by Yu. A. Neretin \cite{Neretin1982, Neretin1983, Neretin1987, Neretin1988, Neretin1989, Neretin1994, NeretinBook}) representations of the diffeomorphism group and Witt algebra on a circle $S^1$ were presented, including the central extension of the Lie algebra known as the Virasoro algebra. In \cite{Boyer2003} general semifinite factor representations of the diffeomorphism group are constructed using the holomorphic extension method (this method was developed by G.I. Ol’shankii \cite{Olshankii1991a,Olshankii1991b}). In \cite{Ismagilov1980} a representation in Fock space is proposed based on a given representation of a group of diffeomorphisms (this method works on manifolds with a nontrivial fundamental group). In the article by Kirillov A. A. \cite{Kirillov1974} a method was suggested for constructing representations of a group of diffeomorphisms based on the orbit method developed by the author \cite{Kirillov2002}. 
	
	\bigskip
	
	In addition, the attention of modern researchers is drawn to the construction of representations of the algebra of vector fields, which is the Lie algebra of the diffeomorphism group. In the works of Billig, Futorny, Rao and coauthors, gauge modules ($A\mathcal{V}$-modules) on various manifolds are considered, namely, on the $n$-dimensional torus \cite{Rao1996,Rao2004,Billig2014torus}, sphere \cite{Billig2019sphere}, affine varieties \cite{Billig2007,Billig2018affine,Billig2026}. A gauge module is constructed as a tensor product $M = A \otimes_\mathbf{k} U$, where $A$ is a space of polinomial functions on the manifold, $U$ is a $\mathfrak{gl}_s$-modulus and $\mathbf{k}$ is an algebraically closed field of characteristic zero. The action of both the functions from the space $A$ and the Lie algebra $\mathcal{V} = \mathrm{Der}_\mathbf{k}(A)$ on these modules is considered. A classification of such modules is constructed, and the question of their irreducibility is solved. 
	
	\bigskip
	
	Our research is devoted to transformational properties of physical systems (fields or quantum objects) under diffeomorphisms. We follow the mathematical approach ``descending'' from the group representations to applications in physics. This approach is focused on two global questions: (i) what representations of the group of diffeomorphisms (or its extensions) are possible in general, (ii) and which of them describe real physical systems?
	
	Naturally, this is an overly complex issue, and we do not address it in this article. Here, we limit ourselves to the simpler problem of constructing representations for the Lie algebra $\xdiff$ of the group $\xDiff$.
	
	Moreover, we do not set ourselves the task of constructing all possible representations of the algebra $\xdiff$, but consider a certain class of representations, which we call ``\textit{ordinary}''. Their representation spaces are vector spaces over the field of complex numbers, and their basis can be composed of vectors that are eigenvectors for the translation generators: $\xItr_i\,\xv{e}_{p\alpha} = p_i\,\xv{e}_{p\alpha}$, where $p_i \in \xR[1]$ is the eigenvalue of the translation generator $\xItr_i$, and $p = (p_1,\, \ldots,\, p_d) \in \xR$ (here $d$ is the dimension of the space). The index $\alpha$ is needed to distinguish between basis vectors with the same set of eigenvalues, $\alpha\in\{1,\, \ldots,\, \xm\}$, where $\xm$ is the same for all sets of eigenvalues $p$ and is called the \textit{multiplicity} 
	
	Ordinary representations of the algebra $\xdiff$ are structured in the same way as those of the group $\mathcal{P}$ (or $\widetilde{\mathcal{P}}$) that describe real physical systems. This is evident from the examples given above. In the space of functions $A_\mu(x)$, the basis consists of plain waves $e_{\mathbf{k}\lambda}\,e^{-i\omega t + i\mathbf{kr}}$, where $\mathbf{k}$ is the wave-vector, $\omega$ is the frequency, and $\lambda$ denotes the polarization ($\lambda\in\{1,2\}$). In the space of states of the Dirac electron, the basis is given by functions $\displaystyle \sqrt{\frac{c}{2E_p}}\, u_{\mathbf{p}\sigma}\, e^{-\frac{i}{\hbar}(E_pt - \mathbf{pr})}$ and $\displaystyle \sqrt{\frac{c}{2E_p}}\, v_{\mathbf{p}\sigma}\, e^{\frac{i}{\hbar}(E_pt - \mathbf{pr})}$, where $\mathbf{p}$ is the pulse, $E_p = \sqrt{p^2c^2 + m^2c^4}$ and $\sigma$ is the spin projection to some axis, $\sigma\in\{-1/2,\, +1/2\}$. In both examples, (i) the Hilbert space is the vector space over the field of complex numbers, (ii) its basis consists of eigenvectors of the translation generators $\xItr_\mu = \partial/\partial x^\mu$ (and the eigenvalues form the wave vector or momentum), (iii) all the eigenvalues are real, (iv) the number of eigenvectors with the same set of eigenvalues is the same for all eigenvalues.
	
	This analogy leads us to the hypothesis that real physical systems in curved spacetime should be described by the ordinary representations of the algebra $\xdiff$. That is why the ordinary representations have been chosen as the subject of our work.
	
	Of course, we are aware of the problems that may arise along this path. First, algebra $\xdiff$ is infinite-dimensional, so, Lie's third theorem may be violated. This means that, probably, not every representation of the algebra $\xdiff$ can be lifted to a representation of the group $\xDiff$ or another locally isomorphic group. Second, we do not know which representations of the algebra $\xdiff$ correspond to real physical systems and which ones do not. However, these issues are not addressed in the article. They are planned to be the subject of further research.
	
	\bigskip
	
	Our approach to this problem was first published in \cite{Gozman2025}
		\footnote{Although, the term ``ordinary representation'' was not introduced there}. 
	It was found that the action of the algebra $\xdiff$ on the space of an ordinary representation is completely defined with $d$ matrices $\xA{i}{p}{q}$ of size $\xm\times\xm$ depending on two vectors $p$, $q$ from the space $\xR$ (these vectors are the sets of eigenvalues of translation generators $\xItr_i$ corresponding to two basis vectors $\xv{e}_{p\alpha}$ and $\xv{e}_{q\beta}$). These matrices were called \textit{structure matrices}. They contain the complete information about an ordinary representation of the algebra $\xdiff$. The properties of the structure matrices were obtained, and a system of functional equations for them was derived. Besides, in \cite{Gozman2025}, the representations of the algera $\xdiff$ were discussed according to which linear homogeneous geometric objects transform%
		\footnote{Linear homogeneous geometric objects include tensor fields, tensor densities, and other objects that are transformed under diffeomorphisms according to representations of the so-called jet groups. For the rigorous definition see, for example, \cite{Ostianu1977, Salvioli1972} and \cite{Kirillov2002}.}. 
	These representations were called \textit{geometric}%
		\footnote{Note that the term ``geometric representation'' was introduced by A.A. Kirillov in the work \cite{Kirillov1974}. This term was used for the representations induced by representations of groups of jets or the product of representations of groups of jets. The definition of geometric representations that we use in the present paper is a special case of the definition introduced by A. A. Kirillov.}, 
	and they are the subclass of the class of ordinary representations. Some properties of the structure matrices of geometric representations were obtained. The most interesting result of \cite{Gozman2025} is that the class of ordinary representations includes nongeometric representations, i. e. representations which do not correspond to transformation properties of any geometric object. An example of nongeometric representations in the space $\xR[2]$ was studied in detail
		\footnote{Note that the representations of the diffeomorphism group obtained in \cite{Ismagilov1980} also are nongeometric, but on manifolds with a nontrivial fundamental group only}.
	
	\bigskip
	
	The present article contains a further development of the approach proposed in \cite{Gozman2025}. 
	The main result of this work is that for $d\geq 3$ the problem of constructing ordinary representations of the algebra $\xdiff$ is reduced to the problem of determining a finite number of unknown matrices satisfying a finite number of conditions.
	
	In order to get this result, we introduce a group $\xLL$ of transformations of the representation space $\xV$. This group is locally isomorphic to the group $\xGL*$, and it is constructed on base of a certain representation of the Lie algebra $\xgl\subset\xdiff$ on the space $\xV$. The group $\xLL$ may be globally isomorphic either to the group $\xGL*$ or to its double-covering group $\widetilde{\mathrm{GL}}^+(d,\mathbb{R})$, dependingly on the representation of the Lie algebra $\xgl$.
	
	An operator of the group $\xLL$ converts a basis vector $\xv{e}_{p\alpha}$ to a linear combination of basis vectors $\xv{e}_{p'\beta}$ with $p' = p\xM^{-1}$ and different $\beta\in\{1,\,2\,\ldots\,\xm\}$, where $\xM$ is a matrix of size $d\times d$, $\det\xM > 0$. Then, a structure matrix $\xA{i}{p}{q}$ is converted to a linear combination of matrices $\xA{j}{p'}{q'}$ with $p' = p\xM^{-1}$, $q' = q\xM^{-1}$ and different $j\in\{1,2,\ldots,d\}$. This circumstance (together with some additional requirements of continuity) makes it possible to select from the entire set of structure matrices  $\{\xA{i}{p}{q}\}_{i\in\{1,2,\ldots,d\}}^{p,q\in\xR}$ a finite subset of matrices $\xAA_i^{[\mu]}$ such that all the structure matrices are expressed through the matrices $\xAA_i^{[\mu]}$ using the transformations constituting the group $\xLL$ 
		\footnote{The sence of the index ``$[\mu]$'' will be explained later in this paper.}.
	
	Additionally, the functional equations for the structure matrices convert to each other under transformations of the group $\xLL$. This makes it possible to select a finite number of functional equations such that all the other equations can be obtained from the selected ones by means of transformations of the group $\xLL$.
	
	Thus, the problem of constructing representations of the algebra $\xdiff$ reduces to a simpler problem --- the search for several unknown matrices satisfying a finite number of conditions. This turns the task of finding such representations into a purely ``technical'' problem which can be solved analytically or with the help of numerical algorithms.
	
	\bigskip
	
	This paper is organized as follows.
	
	In Section \ref{Sec02}, for the convenience of readers, we give a brief summary of the paper \cite{Gozman2025} which are the base of the present research.
	
	Section \ref{Sec03} is devoted to the representation of the group $\widetilde{\mathrm{GL}}^+(d,\mathbb{R})$ (double-covering of the group $\xGL*$) on the representation space. We denote this representation as $\xLL$. This group consists of operators $\xTTT$. Each of these operators corresponds to a homotopic class $[\gamma]$ of paths $\gamma\subset\xGL*$ with the initial point being the identity matrix $\xe$, and the terminal point $\xM$. We show that an operator $\xTTT \in \xLL$ converts a basis vector $\xv{e}_{p\alpha}$ to a linear combination of basis vectors $\xv{e}_{p\xM^{-1},\beta}$ with different $\beta \in \{1,\,2\,\ldots\,\xm\}$, and the coefficients of this linear combination form a matrix $\xKKK(p)$ of size $\xm\times\xm$. Hence, the set of matrices $\bigl\{\xKKK(p)\bigr\}_{\xM\in\xGL*,\; [\gamma]\in\mathscr{P}_{\xe}^{\xM}}^{p\in\xR}$%
		\footnote{Here $\mathscr{P}_{\xe}^{\xM}$ denotes the set of homotopy classes of paths $\gamma\subset\xGL*$ with the fixed initial points $\xe$ and terminal points $\xM$.}
	describe the action of the group $\widetilde{\mathrm{GL}}^+(d,\mathbb{R})$ on the space $\xV$. Then, we formulate equations for constructing matrices $\xKKK(p)$ and analyze their continuity properties.
	
	In Section \ref{Sec04} we show that the matrices $\xK^{[\gamma]}_\xM(p)$ specify the relation between the structure matrices $\xA{i}{p}{q}$ with different values of arguments $p,q\in\xR$. Here we devide the entire set of the structure matrices to subsets which we call $\xMclass$-classes. Two structure matrices belonging to the same $\xMclass$-class can be transformed to each other by means of matrices $\xK^{[\gamma]}_\xM(p)$. This allows to express all the structure matrices of a $\xMclass$-class $\xMclass[][\mu]$ in terms of $d$ structure matrices $\xAA_i^{[\mu]} = \xA{i}{p_\ast}{q_\ast}$ for some fixed $p_\ast$ and $q_\ast$. This reduces the number of matrices to be determined. But the problem remains that the number of $\xMclass$-classes is infinite, so, the number of unknown matrices is also infinite. To solve this problem, we use the properties of continuity of the structure matrices, which follow from the properties of continuity of the matrices $\xK^{[\gamma]}_\xM$. This allows us to select from the entire set of structure matrices $\bigl\{\xA{i}{p}{q}\bigr\}_{i\in\{1,2,\ldots,d\}}^{p,q\in\xR}$ a finite subset of matrices $\xAA^{[\mu]}_i$ (here the index ``$[\mu]$'' denotes a $\xMclass$-class) such that all structure matrices $\xA{i}{p}{q}$ are expressed in terms of the matrices $\xAA^{[\mu]}_i$ and $\xK^{[\gamma]}_\xM(p)$. The total number of the independent matrices $\xAA^{[\mu]}_i$ is $3d$. Some constraints for them are obtained here. 
	
	In Section \ref{Sec05} we show that the functional equations for structure matrices can be transformed to each other by means of the matrices $\xK^{[\gamma]}_\xM(p)$. This fact, as well as the properties of continuity of the structure matrices, allows us to distinguish independent equations from the whole set. We show that the number of independent equations is finite. At the end of this section, we provide a complete list of independent equations and constraints for the structure matrices. Thus, we formulate the problem of constructing representations of the algebra $\xdiff$ as the problem of determining a set of $3d$ matrices $\xAA^{[\mu]}_i$ based on a finite set of conditions.
	
	\bigskip
	
	In this paper we use the following notations.
	
	Points of the space $\xR$ are denoted by Latin lowercase letters (e.g. $x$, $p$, $q$). The same letters denote the sets of coordinates of the corresponding points. Coordinates are numbered with Latin indices $i, j, \ldots, n$ which take values from $1$ to $d$ (e.g. $x^i$, $p_m$, $q_n$). Summation over repeated indices is implied (unless specified otherwise).
	Vectors of the representation space $\xV$ are denoted by bold italic lowercase letters (e.g. $\xv{v}$, $\xv{e}$). Operators acting on the representation space are denoted by bold capital letters with a ``brevis'' sign above (e.g. $\xT$, $\xI$), and $\xid$ is the identity operator. 
	Matrices of size $\xm\times\xm$ which mix vectors of representation space are denoted by capital letters with a ``hat'' (e.g. $\xA{}{}{}$, $\xB$, $\xJ$).
	For the matrices of size $d\times d$ we use letters of slanted sans-serif font with a ``hat'' (e.g. $\xM$, $\xML$).
	The identity matrix of size $\xm\times\xm$ is denoted as $\xE$, and $\xe$ is the identity matrix of size $d\times d$.
	An element of a matrix is denoted as the matrix in parentheses or brackets with the indices on the right (e.g. $\xij{\xM\,}{i}{j}$, $~\xji{\xA{k}{p}{q}}{\alpha}{\beta}$). This allows to avoid a confusion, since a pair of indices can denote a matrix element as well as it can enumerate the matrices themselves (compare: $~\xij{\xM\,}{i}{j}$, $~\xJ_i^j$, $~\xji{\xJ_i^j}{\alpha}{\beta}$).
	The integrals $\displaystyle\int dx~$ and $\displaystyle\xintp{p}$ imply the integration over all the space $\xR$ (unless specified otherwise). 
	%
	%
	All the other notations are explained in the text of the paper.


\section{Preliminaries} \label{Sec02}
	
	Vector fields form an algebra Lie denoted as $\xdiff$. The Lie bracket for them is defined as follows (see \cite{burns1991modern, lee2003introduction, warner1983foundations}):
	\begin{equation} \label{02::004}
		\xij{ \xcomm{\varphi}{\psi} }{i}{}(x) = 
		\varphi^j(x)\,\xdd{\psi^i}{x^j}(x) - \psi^j(x)\,\xdd{\varphi^i}{x^j}(x).
	\end{equation}
	
	
	A representation $\xrep$ of the vector fields is a mapping of vector fields to linear operators acting on a complex vector space $\xV$ called the representation space%
	\footnote{In some papers, the representation operators of vector fields are denoted in the same way as the operators of the vector field itself: $\varphi^i(x)\,\partial/\partial x^i$. We denote a representation operator in a different way $-i\,\xI[\varphi]$, because the vector field formally looks like a differentiation operator. This may lead to a confusuin, because the representation operator does not always act on the representation space as derivative. The factor $-i$ is added to simplify further calculations.} 
	\begin{equation} \label{02::005}
		\xrep: \quad \varphi^i(x) \;\mapsto\; -i\,\xI[\varphi].
	\end{equation} 
	The operators $\xI[\varphi]$ depend on the functions $\varphi(x)$ linearly, so, it is convenient to write
	\begin{equation} \label{02::006}
		\xI[\varphi] = \int dx\, \varphi^i(x)\, \xI_i(x),
	\end{equation}
	where $\xI_i(x)$ also are the operators acting on the representation space $\xV$. Their commutation relations are
	\begin{equation} \label{02::007}
		\xcomm{\xI[\varphi]}{\xI[\psi]} = i\,\xI[\xcomm{\varphi}{\psi}].
	\end{equation}


	\subsection{A brief summary of preceding results} \label{Sec02-2}
	
	Here we list some results obtained in \cite{Gozman2025}.
	
	\medskip
	
	1. For $\varphi^i(x) = \delta^i_n$ the operators $-i\,\xI[\varphi]$ turn into generators of the group of translations%
	\footnote{More rigorously: to the representations of generators of the group of translations on the representation space $\xV$.}
	so we denote them $-i\,\xItr_i$. These operators commute with each other.
	
	\begin{definition} \label{02*001}
		The representation $\xrep$ of the algebra $\xdiff$ is \textit{ordinary},
		if the representation space $\xV$ satisfies the following conditions: 
		
		\begin{enumerate}[label={(\roman*)}]
			\item The representation space $\xV$ is a vector space over the field of complex numbers.
			\item The representation space $\xV$ is the span of common eigenvectors of the operators $\xItr_i$. 
			\item The eigenvalues of these eigenvectors may take any real values%
				\footnote{That is why the multiplier $-i$ in formula \eqref{02::005} is needed. Without this multiplier, the eigenvalues of operators $\xItr_i$ would be imaginary, which would be inconvenient.}. 
			\item The number of the eigenvectors possessing the same set of eigenvalues is the same for any set of eigenvalues.
		\end{enumerate}
	\end{definition}
	The common eigenvectors of the operators $\xItr_i$ we denote as $\xv{e}_{p_1p_2\ldots p_d\alpha}$ or $\xv{e}_{p\alpha}$, where $p_1,\,p_2,\,\ldots,\,p_d$ denote the eigenvalues (i. e. $\xItr_i\,\xv{e}_{p\alpha} = p_i\,\xv{e}_{p\alpha}$), $p_i\in\xR[1]$, and $p = (p_1,\,p_2,\,\ldots,\,p_d)\in\xR$. The index $\alpha$ is needed to distinguish the eigenvectors with the same set of eigenvalues $p$, if there are more than one such vector. This index takes the values from the set $\{1,\, 2,\, \ldots,\, \xm\}$, and $\xm$ does not depend on the set of eigenvalues $p$. We call $p_1,\, p_2,\,\ldots,\, p_d$ the \textit{base numbers} of a basis vector $\xv{e}_{p\alpha}$, and the number $\xm$ the \textit{multiplicity}%
	\footnote{In \cite{Gozman2025} the multiplicity was denoted as $\mathfrak{M}$, but in the present paper the letter $\mathfrak{M}$ is used for other purposes.}
	of the representation $\xrep$ of the algebra $\xdiff$ (the multiplicity may be finite or infinite). The decomposition of a vector $\xv{v}\in\xV$ into the basis vectors $\xv{e}_{p\alpha}$ is
	\begin{equation} \label{02:009a}
		\xv{v} = \sum\limits_{\alpha=1}^\xm\xintp{p} c^\alpha(p)\,\xv{e}_{p\alpha} =
		\xintp{p} c(p)\,\xv{e}_p,
	\end{equation}
	where $\xv{e}_p$ denotes a column of vectors $\xv{e}_{p1},\,\xv{e}_{p2},\,\ldots,\,\xv{e}_{p\xm}$, and $c(p)$ is the row of complex coefficients $c^1(p)$, $c^2(p)$, $\ldots$, $c^\xm(p)$. From eq. \eqref{02:009a} it follows that each vector $\xv{v}\in\xV$ is uniquely defined by a function $c(p): \xR \to \mathbb{C}^\xm$. That is why we say that the representation space $\xV$ of an ordinary representation of the algebra $\xdiff$ is isomorphic to the space of functions $\mathrm{Fun}(\xR,\mathbb{C}^\xm)$ formed by functions $c(p)$.
	
	\begin{remark} \label{lab02:001}
		Modern physics deals with the representations of the algebra $\xdiff$ such that the vectors $\xv{v}\in\xV$ are the $\xm$-component functions of coordinates, $\xv{v} \sim v(x)$, and the basis vectors $\xv{e}_{p\alpha}$ are the plane waves: $\xv{e}_{p\alpha} \sim u_\alpha e^{-ipx}$. The operators of vector fields act on these functions as follows:
		\begin{equation} \label{zz10000}
			-i\xI[\varphi] v_\alpha(x) = \varphi^i(x) \xdd{v_\alpha}{x^i}(i) + 
			\sum\limits_{\beta=1}^\xm \xxij(\hat{M}_\varphi(x))_\alpha^\beta v_\beta(x),
		\end{equation}
		where the matrix $\hat{M}_\varphi(x)$ depends on derivatives of the field $\varphi(x)$.	Such representations in \cite{Gozman2025} are called \textit{geometric}
			\footnote{The gauge modules considered in by Billig, Futorny, Rao and coauthors  \cite{Rao1996,Rao2004,Billig2014torus,Billig2019sphere,Billig2007,Billig2018affine} in $\xR$ are the geometric representations of the algebra $\xdiff$}.
		
		However, in \cite{Gozman2025} it is shown that except of the geometric representations there exist non-geometric ones, for which a vector $\xv{v}$ cannot be represented as a function of coordinates. For non-geometric representations formula \eqref{zz10000} does not make sense. The question of whether non-geometric representations correspond to any physical systems or not is a topic for further research.  
	\end{remark}
	
	
	\medskip
	
	2. We introduce the so-called \textit{increment operators}
	\begin{equation} \label{02:007}
		\xI_i(\Delta) = \int\,dx\,e^{-i\Delta x}\,\xI_i(x).
	\end{equation}
	These operators form the basis of the representation $\xrep$ of the algebra $\xdiff$, i. e. every operator $\xI[\varphi]$ can be decomposed into a linear combination of the operators $\xI_i(\Delta)$. As follows from \eqref{02::007}, these operators satisfy the commutation relations
	\begin{equation} \label{02:008}
		\xcomm{\xI_i(\Delta)}{\xI_j(\Delta')} = 
		\Delta'_i\,\xI_j(\Delta+\Delta') - \Delta_j\,\xI_i(\Delta+\Delta').
	\end{equation}
	
	
	\bigskip
	
	3. Eq. \eqref{02::007} leads to the equality $\xcomm{\xItr_i}{\xI_j(\Delta)} = \Delta_i\,\xI_j(\Delta)$. It follows that the action of the operators $\xI_i(\Delta)$ on the basis vectors $\xv{e}_{p\alpha}$ of the representation space $\xV$ is
	\begin{equation} \label{02:010}
		\xI_i(\Delta)\,\xv{e}_{p\alpha} = \sum\limits_{\beta=1}^\xm\,
		\xji{ \xA{i}{p}{p+\Delta} }{\alpha}{\beta}\,\xv{e}_{p+\Delta,\beta}
		\qquad \text{or} \qquad
		\xI_i(\Delta)\,\xv{e}_p = \xA{i}{p}{p+\Delta}\,\xv{e}_{p+\Delta}.
	\end{equation}
	Here $\xA{i}{p}{p+\Delta}$ are the complex matrices of size $\xm\times\xm$. We call them the \textit{structure matrices}. They provide the comprehensive description of the representation $\xrep$ of the algebra $\xdiff$. 
	
	Since $\xI_i(\Delta=0) = \xItr_i$, the structure matrices possess the property
	\begin{equation} \label{02:010b}
		\left.\xA{i}{p}{q}\right|_{q = p} = p_i\,\xE. 
	\end{equation}
	%
	Besides, they satisfy the system of functional equations
	\begin{equation} \label{02:011}
		\xA{i}{p}{p+\Delta}\,\xA{j}{p+\Delta}{p+\Delta+\Delta'} 
		- \xA{j}{p}{p+\Delta'}\,\xA{i}{p+\Delta'}{p+\Delta+\Delta'} = 
		\Delta_j\,\xA{i}{p}{p+\Delta+\Delta'} - \Delta'_i\,\xA{j}{p}{p+\Delta+\Delta'},
	\end{equation}
	which follow from the commutation relations \eqref{02:008}.
	
	
	\bigskip
	
	4. Let $\xDD_{\hat{A}}$ be the region in $\xR\times\xR$ such that for $(p,q)\in\xDD_{\hat{A}}$ all the structure matrices $\xA{i}{p}{q}$ are differentiable with respect to all the arguments $p_j$ and $q_j$. Let $\xEB\subset\xR$ be the region such that for $p\in\xEB$ the derivatives $\left.\partial\xA{i}{p}{q}/\partial q_j\right|_{q=p}$ exist for any $i,j$.
	For $(p,q)\in\xDD_{\hat{A}}\cap(\xEB\times\xEB)$ the structure matrices satisfy the system of differential equations
	\begin{equation} \label{02:011a}
		\left( p_i\xdd{}{p_j} + q_i\xdd{}{q_j} \right)\,\xA{k}{p}{q} =
		\delta_k^j\,\xA{i}{p}{q} - \xB_i^j(p)\,\xA{k}{p}{q} + \xA{k}{p}{q}\,\xB_i^j(q),
	\end{equation}
	where
	\begin{equation} \label{02:012}
		\xB_i^j(p) = \left.\xdd{\xA{i}{p}{q}}{q_j}\right|_{q=p}.
	\end{equation} 
	%
	%
	
	
	5. Let $\xDD_{\hat{B}}\subset\xEB$ be the region in $\xR$ where all the matrices $\xB_i^j(p)$ are differentiable with respect to all the arguments $p_n$. For $p\in\xDD_{\hat{B}}$ the matrices $\xB_i^j(p)$ satisfy the system of differential equations
	\begin{equation} \label{02:013}
		p_j\,\xdd{\xB_i^m}{p_n}(p) - p_i\,\xdd{\xB_j^n}{p_m}(p) =
		\delta_i^n\,\xB_j^m(p) - \delta_j^m\,\xB_i^n(p)
		+ \xcomm{\xB_i^m(p)}{\xB_j^n(p)}.
	\end{equation}
	
	
	6. The change of basis of the representation space $\xV$ is performed according to the formula
	\begin{equation} \label{02:014}
		\xv{e}*_{p\alpha'} = \sum\limits_{\alpha = 1}^\xm \xji{\xS(p)}{\alpha'}{\alpha}\,\xv{e}_{p\alpha},
		\quad \text{or} \quad 
		\xv{e}*_p = \xS(p)\,\xv{e}_p.
	\end{equation}
	The matrix $\xS(p)$ is invertible for any $p\in\xR$. Under the basis transformation, the matrices $\xA{i}{p}{q}$ and $\xB_i^j(p)$ are transformed according to the formulae
	\begin{equation} \label{02:015}
		\xA*{i}{p}{q} = \xS(p)\,\xA{i}{p}{q}\,\xS^{-1}(q)
	\end{equation}
	and
	\begin{equation} \label{02:016}
		\xB*_i^j(p) = - p_i\,\xdd{\xS}{p_j}(p)\,\xS^{-1}(p) + \xS(p)\,\xB_i^j(p)\,\xS^{-1}(p).
	\end{equation}
	%
	Eq. \eqref{02:015} follows from \eqref{02:010}, and eq. \eqref{02:016} follows from \eqref{02:015} and \eqref{02:012}.
	
	
	\bigskip
	
	7. From \eqref{02:016} it was obtained that in the representation space there exists a basis for which
	\begin{equation} \label{02:017}
		\xB_1^1(p) = \xB_2^2(p) = \ldots = \xB_d^d(p) = 0.
	\end{equation}
	This basis is called the $J$\textit{-basis}. 
	
	Let $\widetilde{\mathbb{R}}^d$ be the subset of $\xR$ containing the vectors $p$ such that all their components $p_i$ are non-zero. Then, for $p\in\widetilde{\mathbb{R}}^d$ the matrices $\xB_i^j(p)$ written in the $J$-basis possess the form
	\begin{equation} \label{02:018}
		\xB_i^j(p) = \frac{p_i}{p_j}\,\xJ_i^j,
	\end{equation}
	where $\xJ_i^j$ are constant matrices satisfying the commutation relations
	\begin{equation} \label{02:019}
		\xcomm{ \xJ_i^n }{ \xJ_j^m } = 
		\delta_i^m\,\bigl( \xJ_i^n - \xJ_j^n \bigr)
		+ \delta_j^n\,\bigl( \xJ_i^m - \xJ_j^m \bigr)
		- \delta^{nm}\,\bigl( \xJ_i^n - \xJ_j^m \bigr),
	\end{equation}
	and $\xJ_1^1 = \xJ_2^2 = \ldots = \xJ_d^d = \xO$. The $J$-basis is defined up to the transformation $\xv{e}*_p = \xSS\,\xv{e}_p$ for $p\in\widetilde{\mathbb{R}}^d$, and $\xSS$ is any constant invertible matrix of size $\xm\times\xm$. For $p\not\in\tilde{\mathbb{R}}^d$ the vectors $\xv{e}_{p\alpha}$ can be chosen arbitrarily. If two representations of the algebra $\xdiff$ are equivalent, their structure matrices written in $J$-basis coincide up to the similarity transformation. 

	
	\subsection{Addition: $\hat{\mathcal{C}}$-basis} \label{Sec02-3}
	
	Here we supplement the results obtained in \cite{Gozman2025} with some new results that are fundamentally important for the present work.
	
	\bigskip
	
	For the $J$-basis, $\xEB = \widetilde{\mathbb{R}}^d$. Consequently, the set $\xR\setminus\xEB$ (that is, the region in which the matrices $\xB_i^j(p)$ do not exist) consists of all the vectors $p\in\xR$ such that at least one of the components $p_1, \ldots, p_d$ vanishes. Thus, the set $\xR\setminus\xEB$ consists of $d$ hyperplanes of dimension $d-1$, that devide the space $\xR$ into $2^d$ disjoint regions. So, the set $\xEB$ is not path-connected. 
	
	
	For the further discussion, it is more convenient to choose a basis in which the set $\xEB$ is path-connected.
	
	\begin{proposition} \label{02:020}
		Let $\xU$ be a constant non-singular complex matrix of size $d\times d$. Then, in the representation space $\xV$ there exists a basis for which
		\begin{equation} \label{02:021}
			\xB_i^j(p) = \xxij(\xU)^j_{j'}\, \hat{\bar{B}}_{i'}^{j'}(p)\, \xxij(\xU^{-1})^{i'}_i,
		\end{equation}
		where
		\begin{alignat}{3}
			\label{02:022a}
			\hat{\bar{B}}_d^{j'}(p) &\, =\, 0 && \quad \text{for} \quad && j' = 1,2,\ldots,d,
		\vspace{10pt} \\
			\label{02:022b}
			\hat{\bar{B}}_{i'}^{j'}(p) &\, =\, \xC_{i'}^{j'} && \quad \text{for} \quad && i',j' \neq d,
		\vspace{10pt} \\
			\label{02:022c}
			\hat{\bar{B}}_{i'}^d(p) &\, =\, \displaystyle
			\frac{\xC_{i'}}{\bar{p}_d} - \sum\limits_{j'=1}^{d-1} \frac{\bar{p}_{j'}}{\bar{p}_d}\,\xC_{i'}^{j'}
			&& \quad \text{for} \quad && i'\neq d,
		\end{alignat}
		$\xC_{i'}^{j'}$ and $\xC_{i'}$, $~i',j'=1,\ldots,d-1$ are the constant matrices of size $\xm\times\xm$, and $\bar{p}_{i'} = p_i\,\xxij(\xU)^i_{i'}$.
	\end{proposition}
	
	This basis is called the $\xC$-basis. The proof of Proposition \ref{02:020} is given in Appendix \ref{Sec-B}.
	
	
	\bigskip
	
	For the $\xC$-basis, the set $\xR\setminus\xEE_{\xB}$ consists of all the vectors $p\in\xR$ for which $\bar{p}_d = p_i \xxij(\xU)^i_d = 0$. This condition results in two linear equations with real coefficients: $p_i\,\xxij(\mathrm{Re}\,\xU)^i_d = 0$ and $p_i\,\xxij(\mathrm{Im}\,\xU)^i_d = 0$. Therefore, the set $\xR\setminus\xEE_{\xB}$ is the subspace in $\xR$ with dimension $d-2$. This subspace does not devide the space $\xR$ into disjoint regions, and the set $\xEE_{\xB}$ is path-connected.
	
	
	Below, for simplicity, we denote the set $\xEE_{\xB}$ for the $\xC$-basis as $\xRR$, and the set $\xR\setminus\xEE_{\xB}$ as $\Omega_0$. The index ``$0$'' means that the set $\Omega_0$ includes the point $\{0\}$. It is convenient to separate this point because of its feature: the subspace $\Omega_0$ depends on the choice of the matrix $\xU$, and the point $\{0\}$ is the only point that enters the subspace $\Omega_0$ independently on what matrix $\xU$ is chosen. The other reason to separate the point $\{0\}$ is that this is the only point invariant with respect to linear coordinate transformations. The meaning of this circumstance will become clear further. So, we devide the subspace $\Omega_0$ into a set $\Omega$ and a unique point $\{0\}$. It is also convenient to introduce the notation $\xRR\cup\{0\} = \xRR_0$. Thus,
	$$  \xR = \xRR \cup \Omega_0 = \xRR \cup \{0\} \cup \Omega = \xRR_0 \cup \Omega. $$
	
	
	\medskip
	
	Constructing the matrices $\xB_i^j(p)$ satisfying system of equations \eqref{02:013} is not a difficult problem. For this purpose, all that is required is to choose several constant matrices, i.e. $\xJ_i^j$ (for $\xJ$-basis) or $\xC_i^j$ and $\xC_i$ (for $\xC$-basis). Therefore, it is quite logical to begin constructing a representation of the algebra $\xdiff$ by choosing the matrices $\xB_i^j(p)$. Later in this paper we show that the matrices $\xB_i^j(p)$ specify the action of the Lie algebra $\mathfrak{gl}(d,\mathbb{R})$ on the representation space $\xV$.
	
	If the matrices $\xB_i^j(p)$ are given, the problem of constructing an ordinary representation of the algebra $\xdiff$ (i. e. finding the structure matrices $\xA{i}{p}{q}$) is reduced to the problem of finding several constant matrices satisfying a finite set of conditions. To prove this is the purpose of the present work. It is not clear whether ordinary representations of the algebra $\xdiff$ exist for any matrices $\xB_i^j(p)$ satisfying equations \eqref{02:013}. However, this issue requires a special study and is beyond the scope of this paper.


\section{Representation of the covering group $\widetilde{\mathrm{GL}}^{+}(d,\mathbb{R})$ on the space $\mathcal{V}$} \label{Sec03}

\subsection{Definition of the group $\mathscr{L}$} \label{Subsec031} 
	
	1. Let us begin our consideration with the diffeomorphisms of the group $\xGL*$:
	\begin{equation} \label{03:001}
		\xg_\xM: \quad x \;\mapsto\; x' = \xM x, \quad \det\xM > 0,
	\end{equation}
	where $\xM$ is a real matrix of size $d\times d$ (here $x$ and $x'$ are considered as columns of $d$ elements). The Lie algebra of the group $\xGL*$ consists of vector fields  
	\begin{equation} \label{03:002}
		\varphi^i(x) = \xxij(\xMC\,)^i_j\, x^j, \qquad \text{or} \qquad 
		\varphi(x) = \xMC x,
	\end{equation} 
	where $\xMC$ is a real matrix of size $d\times d$. According to eq. \eqref{02::006}, the operator $\xI[\varphi]$ for the field \eqref{03:002} is 
	\begin{equation} \label{03:004}
		\xI[\varphi] = \int dx \xxij(\xMC\,)^i_j\, x^j\; \xI_i(x) = \xxij(\xMC\,)^i_j \xI_i^j,
	\end{equation}
	where
	\begin{equation} \label{03:005}
		\xI_i^j = \int dx\, x^j\, \xI_i(x).
	\end{equation}
	Operators \eqref{03:004} form the representation of the Lie algebra $\xgl$, and the operators $\xI_i^j$ are its basis. According to relations \eqref{02::007} and \eqref{02::004},
	\begin{equation} \label{03:034}
		\xcomm{\xI_i^j}{\xI_n^m} = i\,\delta_i^m\,\xI_n^j - i\,\delta_n^j\,\xI_i^m.
	\end{equation}
	
	\bigskip
	
	2. Let us consider a group $\mathscr{P}_{\xe}$ of homotopy classes of paths in $\xGL*$ with the initial point $\xe$
		\footnote{Such groups are discussed in detail in the literature --- see, for example, \cite{Duistermaat2000,PostnikovIV}. Therefore, in this section we provide only a brief description of the structure and properties of the group $\mathscr{P}_{\xe}$.}. 
	This group is a universal covering group for the group $\xGL*$, i. e. $\mathscr{P}_{\xe} \cong \widetilde{\mathrm{GL}}^{+}(d,\mathbb{R})$.
	
	An arbitrary path $\gamma\subset\xGL*$ with the initial point $\xe$ and the terminal point $\xM$ is a smooth mapping
	\begin{equation} \label{03:008}
		\gamma: \quad [0,1] \to\xGL*, \quad t \mapsto \xM(t), \quad \xM(0) = \xe, \quad \xM(1) = \xM. 
	\end{equation}
	A homotopy class $[\gamma]$ of the path $\gamma$ contains all the paths with the initial point $\xe$ and the terminal point $\xM$ homotopy equivalent to $\gamma$.
	
	Let us describe the group properties of homotopy classes.
	
	\medskip
	
	(i) Group multiplication rule:
	
	Let $\gamma_1$ and $\gamma_2$ be two paths in $\xGL*$ with arbitrary terminal points:
	\begin{equation} \label{03:012}
		\begin{array}{lcllll} \displaystyle
			\gamma_1: & \quad [0,1] \to \xGL*, & \quad t \mapsto \xM_1(t), & \quad 
			\xM_1(0) = \xe, & \quad \xM_1(1) = \xM_1,
		\vspace{10pt} \\ \displaystyle
			\gamma_2: & \quad [0,1] \to \xGL*, & \quad t \mapsto \xM_2(t), & \quad 
			\xM_2(0) = \xe, & \quad \xM_2(1) = \xM_2.
		\end{array}
	\end{equation}
	Then, $[\gamma_2]\circ[\gamma_1] = [\overline{\gamma_2\gamma_1}]$, where $\overline{\gamma_2\gamma_1}$ is the path defined as follows
		\footnote{Sometimes, the group multiplication of homotopy classes of paths is based on the pointwise multiplication of paths: $\gamma_2\cdot\gamma_1(t) = \gamma_2(t)\gamma_1(t)$ (see \cite{Duistermaat2000}). This approach is equivalent to the approach we use, because these two paths are homotopic, $\gamma_2\cdot\gamma_1 \sim \overline{\gamma_2\gamma_1}$.}:
	\begin{equation} \label{03:012+1}
		\overline{\gamma_2\gamma_1}: \quad [0,1] \to \xGL*, \quad t \mapsto \xM_{21}(t),
	\end{equation}
	\begin{equation} \label{03-grL-1a}
		\xM_{21}(t) = \left\{\begin{array}{lcl}
			\xM_1(2t) & \quad\text{for}\quad & t \in [ 0,\,1/2 ),
		\vspace{3pt} \\ 
			\xM_2(2t-1)\,\xM_1 & \quad\text{for}\quad & t \in [ 1/2,\,1 ].
		\end{array} \right.
	\end{equation}
	
	\medskip
	
	(ii) The identity element of the group $\mathscr{P}_{\xe}$ is the homotopy class $[\gamma_\mathrm{id}]$ of the path 
	\begin{equation} \label{03-grL-2a}
		\gamma_\mathrm{id}: \quad [0,1] \to \xGL*, \quad t \mapsto \xM(t) = \xe.
	\end{equation}
	The homotopy class $[\gamma_\mathrm{id}]$ contains all the loops (i. e. the paths such that their initial and terminal points coincide with $\xe$) that can be contracted to a point.
	
	\medskip
	
	(iii) The inverse element for the homotopy class $[\gamma]$ is $[\gamma]^{-1} = [\gamma^{-1}]$, where the path $\gamma^{-1}$ is defined as follows:
	\begin{equation} \label{03-grL-3a}
		\gamma^{-1}: \quad [0,1] \to\xGL*, \quad t \mapsto \xM^{-1}(t). 
	\end{equation}
	
	\medskip
	
	Let us consider a fundamental group $\pi_1\bigl(\xGL*\bigr)$ being the normal subgroup the group $\mathscr{P}_{\xe}$. It is well known that $\xGL* \cong \mathscr{P}_{\xe} / \pi_1\bigl(\xGL*\bigr)$. For $d \geq 3$, $\pi_1\bigl(\xGL*\bigr) \cong \mathbb{Z}_2$
	\footnote{See, for example, \cite{hilgert2011structure} --- Proposition 17.2.4, \cite{kirillov2008introduction} --- a table at the end of section 2.5 ``Classical groups'', and \cite{mimura1991topology} --- chapter 2.}.
	So, this group consists of two elements only. One of them is $[\gamma_\mathrm{id}]$. The other one contains all the loops that cannot be contracted to a point. Let us denote it as $[\sigma]$. Evidently, $[\sigma]\circ[\sigma] = [\gamma_\mathrm{id}]$.
	
	It follows from this that for each matrix $\xM\in\xGL*$ there exist only two different homotopy classes of paths with the initial point $\xe$ and the terminal point $\xM$. We denote them as $[\gamma]$ and $[\gamma']$, and they are related as follows: $[\gamma'] = [\gamma]\circ[\sigma] = [\sigma]\circ[\gamma]$. 
	
	\bigskip
	
	2. Let us consider a homomorphism of the group $\mathscr{P}_{\xe}$ to a group $\xLL$ of operators acting on the space $\xV$. For each homotopy class $[\gamma]$ in the group $\mathscr{P}_{\xe}$ there exists an operator $\xTTT$ in the group $\xLL$ (here $\xM$ denotes a terminal point of the path $\gamma$). The group properties of the homotopy classes lead to the corresponding properties of operators $\xTTT$:
	\begin{alignat}{4} \label{03-grL-1b}
		& 1^\circ \quad && 
		\xTTT[\gamma_2][\xM_2]\; \xTTT[\gamma_1][\xM_1] = \xTTT[\overline{\gamma_2\gamma_1}][\xM_2\xM_1],
	\vspace{15pt} \\ \label{03-grL-2b}
		& 2^\circ \quad && 
		\xTTT[\gamma_\mathrm{id}][\xe] = \xid,
	\vspace{15pt} \\ \label{03-grL-3b}
		& 3^\circ \quad && 
		\xTTT[\gamma^{-1}][\xM^{-1}] = \xxij(\xTTT)^{-1}.
	\end{alignat}
	
	Let us denote $\xT^{[\sigma]}_{\xe} = \xT_1$. From the properties of the homotopy class $[\sigma]$ it follows that $\xT_1^2 = \xid$ and $\xT_1 \xTTT = \xTTT \xT_1 = \xTTT[\gamma'][\xM]$. Thus, two operators $\xid$ and $\xT_1$ form the normal subgroup of the group $\xLL$. We denote this subgroup as $\xLL_1$. Two cases are possible:
	\begin{itemize}
		\item If $\xT_1 = \xid$, then the subgroup $\xLL_1$ is trivial, and $\xLL \cong \xGL*$.
		\item If $\xT_1 \neq \xid$, then $\xLL_1\cong\mathbb{Z}_2$, and $\xLL \cong \widetilde{\mathrm{GL}}^+(d,\mathbb{R})$, $\xLL/\xLL_1 \cong \xGL*$.
	\end{itemize}
	Thus, the group $\xLL$ is locally isomorphic to the group $\xGL*$, therefore its Lie algebra is spanned by the operators $\xI_i^j$. Which of these two possibilities is realized depends on the representation space $\xV$ and on the action of operators $\xI_i^j$ on it.
	
	\bigskip
	
	3. Let $\gamma$ be a path defined according to \eqref{03:008}. Let $\gamma_t$ be a path defined as follows:
	\begin{equation} \label{zz000}
		\gamma_t: \quad [0,1] \to\xGL*, \quad s \mapsto \xM(ts), 
	\end{equation}
	where $\xM(t)$ is the same as in \eqref{03:008} (so, $\gamma_t$ is a part of the path $\gamma$ from $\xe$ to $\xM(t)$). Introduce the notation $\xTT(t) = \xTTT[\gamma_t][\xM(t)]$.
	
	\begin{proposition} \label{zz001}
		The operator $\xTT(t)$ satisfies the differential equation
		\begin{equation} \label{03:009}
			\frac{d}{dt}\,\xTT(t) = i \xxij(\xML(t))^i_j\, \xI_i^j\; \xTT(t)
		\end{equation}
		with an additional condition
		\begin{equation} \label{03:010}
			\xTT(0) = \xid,
		\end{equation}
		and%
			\footnote{The equivalence of the two formulae for the matrix $\xML(t)$ folows from Proposition \ref{A:100} --- see Appendix \ref{Sec-A}.}
		\begin{equation} \label{03:011}
			\xML(t) = \frac{d\xM}{dt}(t)\; \xM^{-1}(t) = - \xM(t)\; \frac{d\xM^{-1}}{dt}(t).
		\end{equation}
	\end{proposition}
	%
	%
	\begin{proof}
		As follows from \eqref{03:012+1}, $\gamma_{t+\tau} = \overline{\tilde{\gamma}_\tau\gamma_t}$, where $\tilde{\gamma}_\tau$ is
		\begin{equation} \label{zz002}
			\tilde{\gamma}_\tau:\; [0,1] \to \xGL*,\quad s \mapsto \xM(t+s\tau)\,\xM^{-1}(t).
		\end{equation}
		Due to \eqref{03-grL-1b},
		\begin{equation} \label{zz003}
			\xTT(t+\tau) = \xTTT[\tilde{\gamma}_\tau][\xM(t+\tau)\,\xM^{-1}(t)]\, \xTT(t).
		\end{equation}
		It is evident that $\displaystyle \left.\xTTT[\tilde{\gamma}_\tau][\xM(t+\tau)\,\xM^{-1}(t)]\right|_{\tau=0} = \xTTT[\gamma_{\mathrm{id}}][\xe] = \xid$. Expanding both parts of eq. \eqref{zz003} in a series in terms of $\tau$ up to the first order, we obtain
		\begin{equation} \label{zz004}
			\frac{d}{dt}\xTT(t) = 
			\left.\frac{d}{d\tau}\xTTT[\tilde{\gamma}_\tau][\xM(t+\tau)\,\xM^{-1}(t)]\right|_{\tau=0}\, \xTT(t).
		\end{equation}
		Operator $\displaystyle \left.\frac{d}{d\tau}\xTTT[\tilde{\gamma}_\tau][\xM(t+\tau)\,\xM^{-1}(t)]\right|_{\tau=0}$ is an element of the Lie algebra of the group $\xLL$. Therefore,
		\begin{equation} \label{zz005}
			\left.\frac{d}{d\tau}\xTTT[\tilde{\gamma}_\tau][\xM(t+\tau)\,\xM^{-1}(t)]\right|_{\tau=0} = i \xxij(\xML(t))^i_j\, \xI_i^j,
		\end{equation}
		where $\xML(t)$ is given by \eqref{03:011}. This leads to eq. \eqref{03:009}.
		
		The additional condition \eqref{03:010} follows from that $\gamma_{t=0} = \gamma_{\mathrm{id}}$.
	\end{proof}
	
	As follows from the definition of the operator $\xTT(t)$, $\xTTT = \xTT(1)$. This fact will be widely used below.


\subsection{Action of the group $\mathscr{L}$ on the representation space $\mathcal{V}$}
\label{Subsec032}

	\begin{proposition} \label{03:2:001}
		An operator $\xTT(t)$ transforms a basis vector $\xv{e}_{p\alpha}$ of the representation space $\xV$ to a linear combination of basis vectors $\xv{e}_{p'(t)\beta}$ with $p'(t) = p\xM^{-1}(t)$ and different $\beta$, i. e.
		\begin{equation} \label{03:2:002}
			\xTT(t)\, \xv{e}_{p\alpha} = 
			\sum\limits_{\beta = 1}^\xm \xxij(\xKK(t,p))_\alpha^\beta\; \xv{e}_{p\xM^{-1}(t),\beta}
			\quad \text{or} \quad
			\xTT(t)\, \xv{e}_p = \xKK(t,p)\, \xv{e}_{p\xM^{-1}(t)},
		\end{equation}
		where $\xKK(t,p)$ is a matrix of size $\xm\times\xm$.
	\end{proposition}
	%
	%
	\begin{proof}
		1) Consider the operators
		\begin{equation} \label{03:2:003}
			\xI_n(t) = \xxij(\xTT(t))^{-1} \xItr_n\, \xTT(t), \quad n=1,\,2,\,\ldots,\,d.
		\end{equation}
		Let us calculate the derivative $d/dt\, \xI_n(t)$:
		\begin{equation} \label{03:2:004}
			\frac{d}{dt}\xI_n(t) = \frac{d}{dt}\xxij(\xTT(t))^{-1} \times \xItr_n\, \xTT(t) 
			+ \xxij(\xTT(t))^{-1} \xItr_n \times \frac{d}{dt}\xTT(t).
		\end{equation}
		The derivative $d/dt\, \xTT(t)$ is given by formula \eqref{03:009}, and due to eq. \eqref{A:101} (see Appendix \ref{Sec-A}),
		\begin{equation} \label{03:2:005}
			\frac{d}{dt}\xxij(\xTT(t))^{-1} = 
			- \xxij(\xTT(t))^{-1} \times \frac{d}{dt}\xTT(t) \times \xxij(\xTT(t))^{-1} = 
			-i\, \xxij(\xTT(t))^{-1}\, \xxij(\xML(t))^i_j \xI_i^j.
		\end{equation}
		Substituting \eqref{03:009} and \eqref{03:2:005} to \eqref{03:2:004}, we get
		\begin{equation} \label{03:2:006}
			\frac{d}{dt}\xI_n(t) = i \xxij(\xML(t))^i_j \xxij(\xTT(t))^{-1} \xcomm{\xItr_n}{\xI_i^j}\, \xTT(t).
		\end{equation}
		As mentioned in Subsection \ref{Sec02-2}, $\xItr_n = \xI_\varphi$, where $\varphi^k(x) = \delta^k_n$. Besides, $\xI_i^j = \xI_\psi$, where $\psi^k(x) = x^j\delta_i^k$. Thus, according to formulae \eqref{02::007} and \eqref{02::004}, 
		\begin{equation} \label{03:2:007}
			\xcomm{\xItr_n}{\xI_i^j} = i\,\delta_n^j\,\xItr_i.
		\end{equation}
		Therefore, eq. \eqref{03:2:006} reduces to the form
		\begin{equation} \label{03:2:008}
			\frac{d}{dt}\xI_n(t) = - \xI_i(t)\, \xxij(\xML(t))^i_n.
		\end{equation}
		This is the system of $d$ differential equations enumerated by the index $n$. The additional condition for this system is $\xI_n(0) = \xItr_n$. Solving this system, we get
		\begin{equation} \label{03:2:009}
			\xI_n(t) = \xItr_m\, \xxij(\xM^{-1}(t))^m_n.
		\end{equation}
		
		\medskip
		
		2) Consider the action of the operator $\xItr_n$ on the expression $\xTT(t)\,\xv{e}_{p\alpha}$:
		\begin{equation} \label{03:2:010}
			\begin{array}{c} \displaystyle
				\xItr_n\,\xTT(t)\,\xv{e}_{p\alpha} = 
				\xTT(t) \times \xxij(\xTT(t))^{-1}\, \xItr_n\, \xTT(t) \times \xv{e}_{p\alpha} =
			\vspace{10pt} \\ \displaystyle =
				\xTT(t)\, \xI_n(t)\, \xv{e}_{p\alpha} = 
				\xTT(t)\, \xItr_m\, \xxij(\xM^{-1}(t))^m_n\, \xv{e}_{p\alpha} =
			\vspace{10pt} \\ \displaystyle =
				\xTT(t)\, p_m\, \xxij(\xM^{-1}(t))^m_n\, \xv{e}_{p\alpha} =
				\xxij(p \xM^{-1}(t))_n \xTT(t)\,\xv{e}_{p\alpha}.
			\end{array}
		\end{equation}
		This means that $\xTT(t)\,\xv{e}_{p\alpha}$ is the eigenvector of all the operators $\xItr_n$ with the eigenvalues $p'_n(t) = \xxij(p \xM^{-1}(t))_n$. Formally, this can be expressed by eq. \eqref{03:2:002}.
	\end{proof}

	The action of the operators $\xTTT = \xTT(1)$ on the space $\xV$ is defined by the matrices $\xKK(1,p)$. Since the operators $\xTTT$ depend on the homotopic class $[\gamma]$ only, but not on the path $\gamma$ itself, then the matrices $\xKK(1,p)$ also depend on the homotopic class $[\gamma]$. So, we denote them $\xKK(1,p) = \xKKK(p)$. For operators $\xTTT$ formula \eqref{03:2:002} takes the form
	\begin{equation} \label{3.16_1/2}
		\xTTT\, \xv{e}_{p\alpha} = 
		\sum\limits_{\beta = 1}^\xm \xxij(\xKKK(p))_\alpha^\beta\; \xv{e}_{p\xM^{-1},\beta}
		\quad \text{or} \quad
		\xTTT\, \xv{e}_p = \xKKK(p)\, \xv{e}_{p\xM^{-1}}.
	\end{equation}
	The properties of these matrices follow from the group properties of the operators $\xTTT$:
	\begin{alignat}{4} \label{03:2:022a}
		& 1^\bullet \quad && 
		\xKKK[\gamma_1][\xM_1](p)\, \xKKK[\gamma_2][\xM_2]\bigl(p\xM_1^{-1}\bigr) =
		\xKKK[\overline{\gamma_2\gamma_1}][\xM_2\xM_1](p),
	\vspace{15pt} \\ \label{03:2:022b}
		& 2^\bullet \quad && \xK^{[\gamma_{\mathrm{id}}]}_\xe(p) = \xE,
	\vspace{15pt} \\ \label{03:2:022c}
		& 3^\bullet \quad && \xxij(\xKKK(p\xM))^{-1} = \xKKK[\gamma^{-1}][\xM^{-1}](p).
	\end{alignat}
	(these formulae are obtained using \eqref{SecZ:0031} --- see appendix \ref{Sec-Z}). The matrix $\xK^{[\sigma]}_\xe$ corresponding to the operator $\xT_1$ we denote as $\xK_1(p)$. From $\xT_1^2 = \xid$ and from \eqref{03:2:022a} it follows
	\begin{alignat}{4} \label{03:2:022a!}
		& 1^\bullet \quad && 
		\xxij(\xK_1(p))^2 = \xE,
	\vspace{15pt} \\ \label{03:2:022b!}
		& 2^\bullet \quad && \xK_1(p)\, \xKKK(p) = \xKKK[\gamma'][\xM](p),
	\end{alignat}
	where $[\gamma'] = [\sigma]\circ[\gamma] = [\overline{\sigma\gamma}]$ .


\subsection{Constructing matrices $\hat{K}_{\hat{\mathrm{M}}}^{[\gamma]}$}
\label{Subsec033}
	
	Below we obtain the equations for constructing the matrices $\xKKK$. For this purpose we consider first the action of operators $\xI_i^j$ on the space $\xV$. 

	\begin{lemma} \label{03:2:046}
		Operators $\xI_i^j$ are expressed in terms of operators $\xI_i(\Delta)$ as
		\begin{equation} \label{03:2:047}
			\xI_i^j = \left. i \xdd{}{\Delta_j} \xI_i(\Delta) \right|_{\Delta = 0}.
		\end{equation}
	\end{lemma}
	%
	%
	\begin{proof}
		This immediately follows from the definitions \eqref{02:007} and \eqref{03:005} for the operators $\xI_i(\Delta)$ and $\xI_i^j$.
	\end{proof}
	
	
	\begin{lemma} \label{03:2:048}
		Let $\xv{v}$ be a vector of the representation space $\xV$ defined according to formula \eqref{02:009a}, and the coefficients $c_\alpha(p)$ differ from zero in some subset $\xEE_c \subset \xEB$ and are differentiable in $\xEE_c$. Then,
		\begin{equation} \label{03:2:049}
			\xI_i^j\,\xv{v} = -i \xintp{q} \left(
			q_i \xdd{c}{q_j}(q) + \delta_i^j\, c(q) - c(q)\, \xB_i^j(q) \right)\, \xv{e}_q.
		\end{equation}
	\end{lemma}
	%
	%
	\begin{proof}
		As follows from \eqref{02:010},
		\begin{equation} \label{03:2:050}
			\xI_i(\Delta)\,\xv{v} = \xintp{p} c(p)\, \xA{i}{p}{p+\Delta}\, e_{p+\Delta}
			= \xintp{q} c(q-\Delta)\, \xA{i}{q-\Delta}{q}\, e_{q}.
		\end{equation}
		According to Lemma \ref{03:2:046},
		\begin{equation} \label{03:2:051}
			\xI_i^j\,\xv{v} = \left. i \xdd{}{\Delta_j} \xI_i(\Delta)\, \xv{v} \right|_{\Delta = 0}.
		\end{equation}
		Substituting \eqref{03:2:050} to \eqref{03:2:051} and taking into account that
		\begin{equation} \label{03:2:052}
			\left. \xdd{}{\Delta_j}\,c(q-\Delta) \right|_{\Delta=0} = -\xdd{c}{q_j}(q)
			\quad \text{and} \quad
			\left. \xA{i}{q-\Delta}{q} \right|_{\Delta=0} = q_i \xE
		\end{equation}
		(the last follows from \eqref{02:010b}), we obtain
		\begin{equation} \label{03:2:053}
			\xI_i^j\,\xv{v} = i \xintp{q}\,\left(
			-q_i\,\xdd{c}{q_j}(q) + c(q)\, \left.\xdd{}{\Delta_j}\,\xA{i}{q-\Delta}{q}\right|_{\Delta=0}
			\right)\,e_q.
		\end{equation}
		
		\medskip
		
		To obtain the explicit expression for $\displaystyle \left.\xdd{}{\Delta_j}\,\xA{i}{q-\Delta}{q}\right|_{\Delta=0}$, we use the equality
		\begin{equation} \label{03:2:054}
			\left.\left(\xdd{}{p_j} + \xdd{}{q_j}\right)\,\xA{i}{p}{q}\right|_{q=p} = \delta_i^j\,\xE.
		\end{equation}
		In order to confirm equality \eqref{03:2:054}, we consider the matrix $\xA{i}{p}{q}$ as the function of two variables $P = (p+q)/2$ and $\Delta = q - p$: $~\xA{i}{p}{q} = \hat{A}_i(P,\Delta)$. Then
		\begin{equation} \label{C:001}
			\left(\xdd{}{p_j} + \xdd{}{q_j}\right)\,\xA{i}{p}{q} = \xdd{\hat{A}_i}{P_j}(P,\Delta).
		\end{equation}
		According to \eqref{02:010b}, $\hat{A}_i(P,0) = P_i\,\xE$. So, taking $\Delta = 0$ in \eqref{C:001}, we immediately get \eqref{03:2:054}:
		\begin{equation} \label{C:002}
			\left.\left(\xdd{}{p_j} + \xdd{}{q_j}\right)\,\xA{i}{p}{q}\right|_{q=p} = 
			\xdd{\hat{A}_i}{P_j}(P,0) = \xdd{}{P_j}\,P_i\,\xE = \delta_i^j\,\xE.
		\end{equation}
			
		\medskip
		
		Due to eq. \eqref{03:2:054}, we get
		\begin{equation} \label{03:2:055}
			\left.\xdd{}{\Delta_j}\,\xA{i}{q-\Delta}{q}\right|_{\Delta=0} = 
			\left. -\xdd{}{p_j}\,\xA{i}{p}{q} \right|_{p=q} = 
			\left. \xdd{}{q_j}\,\xA{i}{p}{q} \right|_{p=q} - \delta_i^j\,\xE =
			\xB_i^j(q) - \delta_i^j\,\xE.
		\end{equation}
		Substituting \eqref{03:2:055} to \eqref{03:2:053}, we obtain \eqref{03:2:049}.
	\end{proof}
	
	
	Formula \eqref{03:2:049} allows us to derive an equation for constructing matrices $\xKK(t,p)$.
	
	
	\begin{proposition} \label{03:2:060}
		Let $\gamma$ be a path in $\xGL*$ given by formula \eqref{03:008} such that $p\xM^{-1}(t)\in\xEB$ for all $t\in[0,1]$. Then, the matrix $\xKK(t,p)$ in eq. \eqref{03:2:002} satisfies the following equation:
		\begin{equation} \label{03:2:061}
			\xdd{}{t} \xKK(t,p) = - \xKK(t,p)\: \xxij(\xML(t))^i_j \xB_i^j\bigl(p\xM^{-1}(t)\bigr)
		\end{equation}
		with the additional condition
		\begin{equation} \label{03:2:061+1}
			\xKK(0,p) = \xE.
		\end{equation}
	\end{proposition}
	%
	%
	\begin{proof}
		It is obvious that \eqref{03:010} leads to \eqref{03:2:061+1}. Below we prove that \eqref{03:009} leads to \eqref{03:2:061}.
		
		\medskip
		
		Let us choose some vector $\xv{v} \in \xV$ defined by formula \eqref{02:009a} such that the coefficients $c_\alpha(p)$ differ from zero in some subset $\xEE_c \subset \xEB$.
		
		From eq. \eqref{03:009}
		\begin{equation} \label{03:2:065-2}
			\frac{d}{dt}\, \xTT(t)\,\xv{v} = i\xxij(\xML(t))^i_j \xI_i^j\, \xTT(t)\,\xv{v}.
		\end{equation}
		
		As follows from eq. \eqref{03:2:002},
		\begin{equation} \label{03:2:062}
			\begin{array}{c} \displaystyle 
				\xTT(t)\,\xv{v} = \xintp{p} c(p)\, \xKK(t,p)\, \xv{e}_{p\xM^{-1}(t)} =
			\vspace{10pt} \\ \displaystyle =
				\xintp{q} \det\xM(t)\, c\bigl(q\xM(t)\bigr)\, \xKK\bigl(t,q\xM(t)\bigr)\, \xv{e}_q,
			\end{array}
		\end{equation}
		where $q = p\xM^{-1}(t)$. Below, for simplicity, we write
		\begin{equation} \label{03:2:063}
			\xTT(t)\,\xv{v} = \xintp{q} C(t,q)\, \xv{e}_q,
		\end{equation}
		where
		\begin{equation} \label{03:2:064}
			C(t,q) = \det\xM(t)\: c\bigl(q\xM(t)\bigr)\, \xKK\bigl(t,q\xM(t)\bigr).
		\end{equation}
		
		The left-hand side of eq. \eqref{03:2:065-2} takes the form
		\begin{equation} \label{03:2:065}
			\frac{d}{dt}\, \xTT(t)\,\xv{v} = \xintp{q} \xdd{C}{t}(t,q)\, \xv{e}_q.
		\end{equation}
		
		Now let us turn to the right-hand side of eq. \eqref{03:2:065-2}. Hence, we can transform the right-hand side of eq. \eqref{03:2:065-2} using \eqref{03:2:049}:
		\begin{equation} \label{03:2:067}
			\begin{array}{c} \displaystyle
				i\xxij(\xML(t))^i_j \xI_i^j\, \xTT(t)\, \xv{v} =
			\vspace{10pt} \\ \displaystyle =
				\xxij(\xML(t))^i_j \xintp{q} \left(
				q_i \xdd{C}{q_j}(t,q) + \delta_i^j\, C(t,q) - C(t,q)\, \xB_i^j(q) \right)\, \xv{e}_q.
			\end{array}
		\end{equation}
		The expressions \eqref{03:2:065} and \eqref{03:2:067} must coincide. This results in the equality
		\begin{equation} \label{03:2:068}
			\xdd{}{t}C(t,q) = \xxij(\xML(t))^i_j\left(
			q_i \xdd{C}{q_j}(t,q) + \delta_i^j\, C(t,q) - C(t,q)\, \xB_i^j(q) \right).
		\end{equation}
		Consider the left-hand side of eq. \eqref{03:2:068} first. Due to \eqref{03:2:064},
		\begin{equation} \label{03:2:069}
			\begin{array}{rcl} \displaystyle 
				\xdd{C}{t}(t,q) & = & \displaystyle \frac{d}{dt}\,\det\xM(t) \times 
				c\bigl(q\xM(t)\bigr)\; \xKK\bigl(t,q\xM(t)\bigr) +
			\vspace{10pt} \\ \, & + & \displaystyle
				\left. \det\xM(t)\; c(p)\; \xdd{}{t}\xKK(t,p) \right|_{p = q\xM(t)} +
			\vspace{10pt} \\ \, & + & \displaystyle
				\det\xM(t)\; \xdd{}{p_n} \left.\left( c(p)\, \xKK(t,p)\right)\right|_{p = q\xM(t)}\; 
				\xdd{}{t}\xxij(q\xM(t))_n.
			\end{array}
		\end{equation}
		Using formula \eqref{A:007} (see Appendix \ref{Sec-A}), we get
		\begin{equation} \label{03:2:071}
			\begin{array}{c} \displaystyle
				\frac{d}{dt}\,\det\xM(t) = \xdd{\det\xM(t)}{\xxij(\xM(t))^i_j} \; \frac{d}{dt}\xxij(\xM(t))^i_j =
			\vspace{10pt} \\ \displaystyle =
				\det\xM(t)\; \xxij(\xM^{-1}(t))^j_i\; \frac{d}{dt}\xxij(\xM(t))^i_j =
				\det\xM(t)\; \xtr \xML(t).
			\end{array}
		\end{equation}
		Besides,
		\begin{equation} \label{03:2:072}
			\xdd{}{t} \xxij(q\xM(t))_n = q_k\,\frac{d}{dt} \xxij(\xM(t))^k_n = 
			p_m \xxij(\xM^{-1}(t))^m_k\: \frac{d}{dt} \xxij(\xM(t))^k_n = p_m \xxij(\xMR(t))^m_n,
		\end{equation}
		where
		\begin{equation} \label{03:2:073}
			\xMR(t) = \xM^{-1}(t)\,\frac{d\xM}{dt}(t).
		\end{equation}
		Substituting \eqref{03:2:071} and \eqref{03:2:072} to \eqref{03:2:069}, we reduce the left-hand side of eq. \eqref{03:2:068} to the following form:
		\begin{equation} \label{03:2:074}
			\begin{array}{rcl} \displaystyle
				\xdd{}{t} C(t,q) & = & \displaystyle \det\xM(t)\,\Bigl\{
				\xtr\xML(t)\, c(p)\, \xKK(t,p) + \Bigr.
			\vspace{10pt} \\  \, & + & \displaystyle \left.\Bigl.
				c(p)\: \xdd{}{t} \xKK(t,p) 
				+ p_m \xxij(\xMR(t))^m_n\, \xdd{}{p_n} \Bigl( c(p) \xKK(t,p) \Bigr)
				\Bigr\}\right|_{p = q\xM(t)}.
			\end{array}
		\end{equation}
		
		Now let us substitute \eqref{03:2:064} to the right-hand side of eq. \eqref{03:2:068}. Its first term is
		\begin{equation} \label{03:2:075}
			\begin{array}{c} \displaystyle
				q_i \xxij(\xML(t))^i_j \xdd{}{q_j} C(t,q) =
			\vspace{10pt} \\ \displaystyle = 
				\det\xM(t)\; q_i \xxij(\xML(t))^i_j \left.\xdd{}{p_n}
				\left(c(p)\,\xKK(t,p)\right)\right|_{p = q\xM(t)}\; \xdd{}{q_j}\xxij(q\xM(t))_n = 
			\vspace{10pt} \\ \displaystyle = \det\xM(t)\; \left.
				p_m \xxij(\xM^{-1}(t))^m_i \xxij(\xML(t))^i_j \xxij(\xM(t))^j_n\; 
				\xdd{}{p_n}	\left(c(p)\,\xKK(t,p)\right) \right|_{p = q\xM(t)} =
			\vspace{10pt} \\  \displaystyle = \det\xM(t)\; \left.
				p_m \xxij(\xMR(t))^m_n \xdd{}{p_n} \left(c(p)\,\xKK(t,p)\right) \right|_{p = q\xM(t)}.
			\end{array}
		\end{equation}
		After trivial transformations of two other terms, the right-hand side of eq. \eqref{03:2:068} takes the form
		\begin{equation} \label{03:2:076}
			\begin{array}{c} \displaystyle
				\xxij(\xML(t))^i_j\left(q_i \xdd{C}{q_j}(t,q) + \delta_i^j\, C(t,q) - C(t,q)\, \xB_i^j(q) \right) = 
			\vspace{10pt} \\ \displaystyle =
				\det\xM(t)\, \Bigl\{ p_m \xxij(\xMR(t))^m_n \xdd{}{p_n} \left(c(p)\,\xKK(t,p)\right) + \Bigr.
			\vspace{10pt} \\ \displaystyle \left. \Bigl.
				+ \xtr \xML(t)\, c(p)\, \xKK(t,p)
				- c(p)\, \xKK(t,p) \; \xxij(\xML(t))^i_j\, \xB_i^j(q) \Bigr\}\right|_{p = q\xM(t)}.
			\end{array}
		\end{equation}
		
		Expressions \eqref{03:2:074} and \eqref{03:2:076} are the left- and right-hand sides of eq. \eqref{03:2:068}, so they must be equal to each other. The terms containing $\xxij(\xMR(t))^m_n$ and $\xtr \xML(t)$ in these expressions are identical, and the requirement of equality of the remaining terms leads to equation \eqref{03:2:061}. 
	\end{proof}
	
	
	Equation \eqref{03:2:061} with the additional condition \eqref{03:2:061+1} allows to construct matrices $\xKKK(p)$, if the homotopic class $[\gamma]$ contains a path $\gamma$ such that $p(t) = p\xM^{-1}(t)\in\xEE_{\xB}$ for all $t\in [0,1]$. Such a path exists if $p(0) = p$ and $p(1) = p\xM^{-1}$ belong to the same connected component of $\xEE_{\xB}$. But this requirement can be violated (i) if the set $\xEE_{\xB}$ is not path-connected and $p$ and $p\xM^{-1}$ belong to different connected components of this set; (ii) if $p$ or $p\xM^{-1}$ (or both) lies on a boundary of the set $\xEE_{\xB}$.
	
	The first problem can be avoided completely by using a $\xC$-basis. As it is shown in subection \ref{Sec02-3}, for the $\xC$-basis $\xEE_{\xB} = \xRR$ is the path-connected set. The second problem takes place if $p \text{ or } p\xM^{-1} \in\Omega$ (or both) or if $p = 0$. 
	
	The case $p \text{ or } p\xM^{-1} \in\Omega$ can be bypassed by choosing another $\xC$-basis that differs from the initial $\xC$-basis in the matrix $\xU$ (see Proposition \ref{02:020}). The sets $\xRR$ and $\Omega$ for the new $\xC$-basis differ from those for the initial one, thus, the new $\xC$-basis can be chosen such that $p,\, p\xM^{-1} \in \xRR$. In order to obtain the matrix $\xKKK(p)$ in the initial $\xC$-basis, one should construct it in the new $\xC$-basis using eqs. \eqref{03:2:061}, \eqref{03:2:061+1} and then perform the transition to the initial one. 
	
	The problem remains only for the case $p=0$ since this point does not belong to $\xRR$ independingly on the choice of $\xC$-basis. So, the matrix $\xKKK(0)$ cannot be constructed with the help of eqs. \eqref{03:2:061}, \eqref{03:2:061+1}. However, this matrix can be obtained based on general considerations about how the operators $\xI_i^j$ act on the vectors $\xv{e}_{0\alpha}$.
	
	
	\medskip
	
	Denote $\xV_0$ the subspace of $\xV$ spanned by the vectors $\xv{e}_{0\alpha}$, $\alpha = 1,\,2,\,\ldots,\,\xm$. The subspace $\xV_0$ is invariant with respect to all the diffeomorphisms of the group $\xGL*$. Consequently, the subspace $\xV_0$ is invariant with respect to the operators $\xI_i^j$ as well. So, 
	\begin{equation} \label{03:02:077-43}
		\xI_i^j\, \xv{e}_{0\alpha} = \sum\limits_{\beta=1}^\xm 
		\xji{\hat{\mathcal{B}}_i^j}{\alpha}{\beta}\, \xv{e}_{0\beta}
		\quad \text{or} \quad
		\xI_i^j\, \xv{e}_0 = \hat{\mathcal{B}}_i^j\, \xv{e}_0.
	\end{equation}
	The only constraint for the matrices $\hat{\mathcal{B}}_i^j$ is the commutation relations
	\begin{equation} \label{03:02:077-143}
		\xcomm{\hat{\mathcal{B}}_n^m}{\hat{\mathcal{B}}_i^j} = 
		i\,\delta_i^m\,\hat{\mathcal{B}}_n^j - i\,\delta_n^j\,\hat{\mathcal{B}}_i^m.
	\end{equation}
	that follow from the commutation relations \eqref{03:034}.
	
	\medskip
	
	(Note that eqs. \eqref{03:02:077-43} and \eqref{03:02:077-143}, as well as the Proposition \ref{03:3e5-1} below, are correct for any basis, not for the $\xC$-basis only.)
	
	
	\begin{proposition} \label{03:3e5-1}
		\begin{equation} \label{03:3e5-2}
			\xdd{}{t}\,\xKK(t,0) = \xKK(t,0) \times i\xxij(\xML(t))^i_j \, \hat{\mathcal{B}}_i^j
		\end{equation}
		with the additional condition
		\begin{equation} \label{03:3e5-11}
			\xKK(0,0) = \xE.
		\end{equation}
	\end{proposition}
	%
	%
	\begin{proof}
		Consider eq. \eqref{03:009} assumig that the operators in its left- and ight-hand sides act on the subspace $\xV_0$. Operator $\xTT(t)$ acts on the subspace $\xV_0$ according to formula $\xTT(t) e_{0\alpha} = \xxij(\xKK(t,0))_\alpha^\beta\,e_{0\beta}$, or $\xTT(t) e_0 = \xKK(t,0)\,e_0$. The action of the operator $\xI_i^j$ on $\xV_0$ is given by formula \eqref{03:02:077-43}. So, eq. \eqref{03:3e5-2} can be easily obtained using formula \eqref{SecZ:0031} (see Appendix \ref{Sec-Z}). The additional condition \eqref{03:3e5-11} follows from the equality $\xTT(0) = \xid$.
	\end{proof}
	
	Thus, the matrix $\xKKK(0)$ can be constructed by means of eq. \eqref{03:3e5-2} and additional condition \eqref{03:3e5-11}.
	
	
	\medskip
	
	From Propositions \ref{03:2:060} and \ref{03:3e5-1} it follows a consequence important for the remaining part of the article:
	
	\begin{consequence} \label{Sec03:concequence-001} $\,$
		
		1) Let $\gamma$ be a path in $\xGL*$ given by eq. \eqref{03:008} such that $p\xM^{-1}(t)\in\xEB$ for all $t\in[0,1]$. 
		Then, the matrix $\xKK(t,p)$ is continuous with respect to the parameter $t$.
		
		2) The matrix $\xKK(t,0)$ is continuous with respect to the parameter $t$.
		
		For the matrix $\xKK(t,p)$ written in the $\xC$-basis, these two statements can be combined into one:
		
		If $p\xM^{-1}(t)\in\xRR_0$ for all $t\in[0,1]$, then the matrix $\xKK(t,p)$ is continuous with respect to the parameter $t$.
		
	\end{consequence}


\section{Reducing structure matrices to a finite set of matrices} \label{Sec04}

	As was mentioned above, the structure matrices completely define an ordinary representation of the algebra $\xdiff$. Therefore, in order to construct an ordinary representation of the algebra $\xdiff$, we have to find structure matrices.

	Using the transformations of the group $\xLL$, it is possible to express the structure matrices with different arguments $p,\,q$ through each other. This leads to the fact that all the structure matrices are expressed in terms of matrices $\xKKK(p)$ and a finite set of additional matrices. These additional matrices will play the role of new variables to be determined. Thus, the problem of determining all the set of structure matrices $\bigl\{\xA{i}{p}{q}\bigr\}_{i\in\{1,2,\ldots,d\}}^{p,q\in\xR}$ is reduced to a much simpler problem of determining a finite number of unknown matrices. The purpose of this section is to prove this fact.
	
	\medskip
	
	In this and the next sections the structure matrices are written in $\xC$-basis.  
	

\subsection{$\xMclass[\nu]$-classes of sets of vectors} \label{Sec04-1}
	
	\begin{definition} \label{04:901}
		Let $( u^{(1)},\, u^{(2)},\, \ldots,\, u^{(\nu)} )$ and $( v^{(1)},\, v^{(2)},\, \ldots,\, v^{(\nu)} )$ be two ordered sets of $\nu$ vectors in $\xR$. These sets of vectors are \textit{$\xMclass$-related}, if there exists a non-singular matrix $\xM$ of size $d\times d$ with positive determinant such that $v^{(\mu)} = u^{(\mu)}\xM$ for each $\mu = 1,2,\ldots,\nu$
			\footnote{The vectors $u^{(\mu)}$ and $v^{(\mu)}$ are represented as rows of $d$ components.}.
		All $\xMclass$-related ordered sets of $\nu$ vectors form a \textit{$\xMclass[\nu]$-class}.
	\end{definition}
	
	
	In a list below we present the complete classification of $\xMclass[2]$-classes which is necessary for further discussion. This list indicates which ordered pairs of vectors are included in different $\xMclass[2]$-classes: letters $u$ and $v$ denote nonzero vectors in the space $\xR$, different letters for linearly independent vectors, and letter $a$ means a real nonzero number, $a\in\xR[1]\setminus\{0\}$. For example, $(u,v)$ denotes a pair of linearly independent vectors, and $(u,au)$ denotes a pair of collinear vectors connected by a nonzero proportionality coefficient $a$.
	
	\bigskip
	
	The list of $\xMclass[2]$-classes in $\xR$, $d\geq 3$:
	
	\bigskip
	\begin{tabular}{clll}
		$\bullet$ & $\xMclass[2][1]$
		& contains the unique pair of vectors                       & $(0,0)$
		\\
		$\bullet$ & $\xMclass[2][2]$
		& contains all the pairs of vectors                         & $(u,0)$
		\\
		$\bullet$ & $\xMclass[2][3]$
		& ......................................................... & $(0,v)$
		\\
		$\bullet$ & $\xMclass[2][4_a]$ 
		& ......................................................... & $(u,au)$
		\\
		$\bullet$ & $\xMclass[2][5]$
		& ......................................................... & $(u,v)$
	\end{tabular}
	\bigskip
	
	The $\xMclass[2]$-classes don't overlap with each other, and their union is the entire space $\xR\times\xR$. There are an infinite number of $\xMclass[2]$-classes $\xMclass[2][4_a]$, since the parameter $a$ takes an infinite number of values.
	
	Note that the lists of $\xMclass[2]$-classes in the spaces $\xR[1]$ and $\xR[2]$ differ from that is presented above and require a special consideration. This is one of the reasons why we don't consider these spaces in this paper.


\subsection{Relationship between structure matices in terms of matrices $\hat{K}\strut^{[\gamma]}_{\hat{\mathrm{M}}}(p)$} \label{Sec04-2}
	
	Let $\gamma$ be a path in $\xGL*$ given as \eqref{03:008}. For this path the operator $\xTT(t)$ is defined by equation \eqref{03:009} with the additional condition \eqref{03:010}. 
	
	\begin{lemma} \label{04:2:001}
		\begin{equation} \label{04:2:002}
			\xxij(\xTT(t))^{-1}\; \xI_n\bigl(\Delta\xM^{-1}(t)\bigr)\; \xTT(t) = 
			\xI_m(\Delta)\; \xxij(\xM^{-1}(t))^m_n.
		\end{equation}
	\end{lemma}
	%
	%
	\begin{proof}
		Introduce the notation
		\begin{equation} \label{04:2:003}
			\xI_n(t,\Delta) = \xxij(\xTT(t))^{-1}\, \xI_n\bigl(\Delta\xM^{-1}(t)\bigr)\; \xTT(t).
		\end{equation}
		Since $\xM(0) = \xe$ and $\xTT(0) = \xid$,
		\begin{equation} \label{04:2:004}
			\xI_n(0,\Delta) = \xI_n(\Delta).
		\end{equation}
		Let us calculate the derivative 
		\begin{equation} \label{04:2:1*} 
			\begin{array}{rcl} 
				\displaystyle \xdd{}{t}\,\xI_n(t,\Delta) & = & \displaystyle 
				\frac{d}{dt}\xxij(\xTT(t))^{-1} \times \xI_n\bigl(\Delta\xM^{-1}(t)\bigr)\; \xTT(t) \:+
			\vspace{10pt} \\ ~ & + & \displaystyle
				\xxij(\xTT(t))^{-1} \times \xdd{}{t}\xI_n\bigl(\Delta\xM^{-1}(t)\bigr) \times \xTT(t) \:+
			\vspace{10pt} \\ ~ & + & \displaystyle
				\xxij(\xTT(t))^{-1} \; \xI_n\bigl(\Delta\xM^{-1}(t)\bigr) \times \frac{d}{dt}\xTT(t).
			\end{array}	
		\end{equation}
		Derivatives $\displaystyle \frac{d}{dt}\xTT(t)$ and $\displaystyle \frac{d}{dt}\xxij(\xTT(t))^{-1}$ are given by formulae \eqref{03:009} and \eqref{03:2:005}. So, let us consider $\displaystyle \xdd{}{t}\xI_n\bigl(\Delta\xM^{-1}(t)\bigr)$.
		
		Let $\Delta(t) = \Delta \xM^{-1}(t)$. Then,
		\begin{equation} \label{04:2:2*}
			\begin{array}{rcl} \displaystyle
				\xdd{}{t}\xI_n\bigl(\Delta(t)\bigr) & = & \displaystyle 
				\frac{d\Delta_j(t)}{dt} \times \xdd{}{\Delta_j(t)} \xI_n\bigl(\Delta(t)\bigr) \: =
			\vspace{10pt} \\ \displaystyle ~ & = & \displaystyle 
				\Delta_l\, \frac{d}{dt}\xxij(\xM^{-1}(t))^l_j\, 
				\xdd{}{\Delta_j(t)} \xI_n\bigl(\Delta(t)\bigr) \: =
			\vspace{10pt} \\ \displaystyle ~ & = & \displaystyle
				\Delta_l\, \xxij(\xM^{-1}(t))^l_i\, \xxij(\xM(t))^i_m
				\frac{d}{dt}\xxij(\xM^{-1}(t))^m_j\, 
				\xdd{}{\Delta_j(t)} \xI_n\bigl(\Delta(t)\bigr) \: =
			\vspace{10pt} \\ \displaystyle ~ & = & \displaystyle
				- \Delta_i(t)\, \xxij(\xML(t))^i_j\, \xdd{}{\Delta_j(t)} \xI_n\bigl(\Delta(t)\bigr).	
			\end{array}	
		\end{equation}
		Substituting \eqref{03:009}, \eqref{03:2:005} and \eqref{04:2:2*} to \eqref{04:2:1*}, we get
		\begin{equation} \label{04:2:3*}
			\xdd{}{t}\,\xI_n(t,\Delta) = \xxij(\xTT(t))^{-1} \left\{
			- \Delta_i(t)\,\xdd{}{\Delta_j(t)} \xI_n\bigl(\Delta(t)\bigr)
			+ i \xcomm{ \xI_n\bigl(\Delta(t)\bigr) }{ \xI_i^j }
			\right\}\, \xxij(\xML(t))^i_j\, \xTT(t).
		\end{equation}
		
		Since $\xI_n(\Delta) = \xI_\varphi$ with $\varphi^k(x) = \delta_n^k\,e^{-i\Delta x}$, and $\xI_i^j = \xI_\psi$ with $\psi^k(x) = x^j\,\delta^k_i$, due to \eqref{02::007} and \eqref{02::004},
		\begin{equation} \label{04:2:007}
			\begin{array}{rcl} \displaystyle
				\xcomm{\xI_n(\Delta)}{\xI_i^j} & = & \displaystyle 
				i \int dx \left( \delta_i^k\,\delta_n^j + i\,\Delta_i\,x^j\,\delta_n^k \right)\, 
				e^{-i\Delta x}\, \xI_k(x) =
			\vspace{10pt} \\ ~ & = & \displaystyle 
				i\,\delta_n^j\,\xI_i(\Delta) - i\,\Delta_i\,\xdd{}{\Delta_j} \xI_n(\Delta).
			\end{array}
		\end{equation}
		Substituting this to \eqref{04:2:3*}, we get 
		\begin{equation} \label{04:2:4*}
			\xdd{}{t}\,\xI_n(t,\Delta) = 
			- \xxij(\xTT(t))^{-1} \xI_i\bigl(\Delta(t)\bigr) \xxij(\xML(t))^i_n\, \xTT(t) =
			- \xI_i(t,\Delta)\, \xxij(\xML(t))^i_n.
		\end{equation}
		The solution for this equation with the additional condition \eqref{04:2:004} is
		\begin{equation} \label{04:2:5*}
			\xI_n(t,\Delta) = \xI_m(\Delta)\,\xxij(\xM^{-1}(t))^m_n.
		\end{equation}
		Taking into account the definition \eqref{04:2:003} for $\xI_n(t,\Delta)$, we get \eqref{04:2:002}.
	\end{proof}		
	
	
	\begin{proposition} \label{04:2:014}
		\begin{equation} \label{04:2:015}
			\xA{n}{p\xM^{-1}(t)}{q\xM^{-1}(t)} = 
			\xxij(\xKK(t,p))^{-1}\;\xA{m}{p}{q}\;\xKK(t,q)\, \xxij(\xM^{-1}(t))^m_n.
		\end{equation}
	\end{proposition}
	%
	%
	\begin{proof}
		Let us take eq. \eqref{04:2:002} and act with it on a basis vector $\xv{e}_{p\alpha}$.
		Multiplying both parts on $\xTT(t)$, we get
		\begin{equation} \label{04:2:015-1}
			\xI_n\bigl(\Delta\xM^{-1}(t)\bigr)\; \xTT(t)\; \xv{e}_{p\alpha} = 
			\xTT(t)\; \xI_m(\Delta)\; \xxij(\xM^{-1}(t))^m_n\; \xv{e}_{p\alpha}.
		\end{equation}
		From \eqref{03:2:002} and \eqref{02:010}, due to \eqref{SecZ:0031} we get
		\begin{equation} \label{04:2:015-3}
			\xKK(t,p)\; \xA{n}{p\xM^{-1}(t)}{q\xM^{-1}(t)} = 
			\xxij(\xM^{-1}(t))^m_n\; \xA{m}{p}{q}\; \xKK(t,q), 
		\end{equation}
		where $q = p + \Delta$. This is equivalent to \eqref{04:2:015}.
	\end{proof}
	
						
	Proposition \ref{04:2:014} leads to the following statement:
	
	\begin{consequence} \label{04:008}
		If two pairs of vectors $(p,q)$ and $(p',q')$ belong to the same $\xMclass[2]$-class, then there exists a path $\gamma\subset\xGL*$ defined according to \eqref{03:008} such that
		\begin{equation} \label{04:008a} 
			\xA{n}{p'}{q'} = 
			\xxij(\xKKK(p))^{-1}\;\xA{m}{p}{q}\;\xKKK(q)\; \xxij(\xM^{-1})^m_n.
		\end{equation}
		The matrix $\xM$, being the terminal point of the path $\gamma$, is such that $p' = p\xM^{-1}$ and $q' = q\xM^{-1}$.
	\end{consequence}	
							

	\begin{definition} \label{04:007*}
		The structure matrices $\xA{i}{p}{q}$ and $\xA{j}{p'}{q'}$ are \textit{$\xMclass$-related}, or belong to the same \textit{$\xMclass$-class}, if the pairs of vectors $(p,q)$ and $(p',q')$ belong to the same $\xMclass[2]$-class.
	\end{definition}
	
	Since there exists a natural one-to-one correspondence between $\xMclass[2]$-classes of pairs of vectors and $\xMclass$-classes of structure matrices, the notations for $\xMclass[2]$-classes and $\xMclass$-classes are similar. For example, $\xA{i}{p}{q}\in \xMclass[][5]$ means that $(p,q)\in \xMclass[2][5]$. Similarly to $\xMclass[2]$-classes of pairs of vectors, $\xMclass$-classes of structure matrices don't overlap with each other, and the complete set of the structure matrices is the union of $\xMclass$-classes.


\subsection{Continuity of matrices $\xA{i}{p}{q}$} \label{Sec04-3}
		
	Recall that in this section the structure matrices are written in $\xC$-basis.
	
    As mentioned above, the $\xMclass[2]$-classes are the subsets of the space $\xR\times\xR$. On the other hand, $\xR = \xRR_0\cup\Omega$. Thus, we can write
    \begin{equation} \label{04:903}
    	\begin{array} {rcl} \displaystyle
    		\xR\times\xR & = & \xMclass[2][1] \cup \xMclass[2][2] \cup \xMclass[2][3] 
     		\cup \bigcup\limits_{a\in\xR[1]\setminus\{0\}} \xMclass[2][4_a] \cup \xMclass[2][5] =
     	\vspace{10pt} \\ \displaystyle
     		& = & \bigl(\xRR_0\times\xRR_0\bigr) \; \cup \; \bigl(\xRR_0\times\Omega\bigr) \; \cup \; \bigl(\Omega\times\xRR_0\bigr) \; \cup \; \bigl(\Omega\times\Omega\bigr).
    	\end{array}
    \end{equation}
     
    \medskip
     
    \begin{itemize}
    	\item[-] The set $\xRR_0\times\xRR_0$ intersects with all the $\xMclass[2]$-classes.
     	\item[-] The set $\xRR_0\times\Omega$ intersects with the $\xMclass[2]$-classes $\xMclass[2][3]$, $\xMclass[2][4_a]$ and $\xMclass[2][5]$, but not with $\xMclass[2][1]$ and $\xMclass[2][2]$.
     	\item[-] The set $\Omega\times\xRR_0$ intersects with the $\xMclass[2]$-classes $\xMclass[2][2]$, $\xMclass[2][4_a]$ and $\xMclass[2][5]$, but not with $\xMclass[2][1]$ and $\xMclass[2][3]$.
     	\item[-] The set $\Omega\times\Omega$ intersects with $\xMclass[2]$-classes $\xMclass[2][4_a]$ and $\xMclass[2][5]$ only.
	\end{itemize}
     
     Let us introduce a notation: 
     $\xMclass*[2][\mu] = \xMclass[2][\mu] \cap (\xRR_0\times\xRR_0)$. Note that $\xMclass*[2][\mu]$ are path-connected subsets in $\xR\times\xR$. We say that $\xA{i}{p}{q}\in\xMclass*[][\mu]$ if $(p,q)\in\xMclass*[2][\mu]$. Recall that $\xMclass[2]$-classes $\xMclass[2][4_a]$ and $\xMclass[2][5]$ consist of pairs of non-zero vectors, therefore $p,q\in\xRR \Rightarrow (p,q)\in \xMclass*[2][4_a] \text{ or } \xMclass*[2][5]$.
     
    
	\begin{proposition} \label{04-3:000}
    	Sets $\xMclass*[2][\mu] \subset \xR\times\xR$ are the regions of continuity of matrices
     	$\xA{n}{p}{q}$. 
	\end{proposition}
     %
     %
     \begin{proof}
     	Let $p(t)$ and $q(t)$, $t\in[0,1]$, be continuous functions such that $\bigl(p(t),q(t)\bigr)\in\xMclass*[2][\mu]$ for all $t$ (this implies that $p(t), q(t)\in\xRR_0$). Then, there exists a path $\gamma$ defined according to \eqref{03:008} such that $p(t) = p(0)\, \xM^{-1}(t)$, $q(t) = q(0)\, \xM^{-1}(t)$. Due to \eqref{04:2:015},
     	\begin{equation} \label{04-3:0001}
     		\xA{n}{p(t)}{q(t)} = \xxij[\xKK\bigl(t,p(0)\bigr)]^{-1}\; \xA{m}{p(0)}{q(0)}\; \xKK\bigl(t,q(0)\bigr)\; \xxij(\xM^{-1}(t))^m_n. 
     	\end{equation}
     	Due to Consequence \ref{Sec03:concequence-001}, the matrices $\xKK\bigl(t,q(0)\bigr)$ and $\xxij[\xKK\bigl(t,p(0)\bigr)]^{-1}$ are continuous. The matrix $\xM^{-1}(t)$ is also continuous according to the difinition of the path $\gamma$. So, the matrix $\xA{n}{p(t)}{q(t)}$ also is continuous. It follows that the matrix $\xA{n}{p}{q}$ is continuous with respect to the arguments $p$ and $q$ in $\xMclass*[2][\mu]$.
    \end{proof}

	\begin{proposition} \label{04-3:001}
		The matrices $\xA{i}{p}{q}$ satisfying system of functional equations \eqref{02:011} are continuous functions of arguments $p,q$ for 
		$(p,q)\in W = \xMclass*[2][5] \cup \bigcup\limits_{a\in\xR[1]\setminus\{0\}} \xMclass*[2][4_a]$.
	\end{proposition}
	%
	%
	\begin{proof} $\,$
		
		1. The continuity of matrices $\xA{i}{p}{q}$ in $\xMclass*[2][5]$ is already proven --- see Proposition \ref{04-3:000}.
		
		\medskip
		
		2. Let us take some $p\in\xRR$ and some $a\in\xR[1]\setminus\{0\}$. So, $(p,ap)\in\xMclass*[2][4_a]$. Let $V\subset\xRR\times\xRR$ be some neighborhood of the point $(p,ap)$. It is evident that any neighborhood $V$ of the point $(p,ap)$ contains an infinite number of points $(p,q)\in\xMclass*[2][5]$.  
		
		Let us consider the matrices $\xA{i}{p}{q}$ for $(p,q)\in V$. Let $\Delta$ be a vector in $\xR$ chosen in such a way: $\Delta = \alpha p + \beta q + r$, where $\alpha,\beta$ are some fixed non-zero real numbers, and $r$ is any fixed vector belonging to the subspace $\Omega$. This choice ensures that vector $\Delta$ is linearly independent of vectors $p$ and $q$, and that vectors $p+\Delta$ and $q-\Delta$ belong to $\xRR$.
		
		According to system of equations \eqref{02:011}, 
		\begin{equation} \label{04-3:002}
			\xA{i}{p}{q} = \frac{1}{p_i - q_i + 2\Delta_i}\left(
			\xA{i}{p}{p+\Delta}\xA{i}{p+\Delta}{q} - \xA{i}{p}{q-\Delta}\xA{i}{q-\Delta}{q} \right).
		\end{equation}
		All the four pairs of vectors $(p,p+\Delta),\, (p+\Delta,q),\, (p,q-\Delta),\,(q-\Delta,q)\in\xMclass*[2][5]$. So, according to Proposition \ref{04-3:000}, all the four structurematrices in the right-hand side of eq. \eqref{04-3:002} are continuous with respect to all their arguments. Therefore, the matrix $\xA{i}{p}{q}$ in the left-hand side of eq. \eqref{04-3:002} also is a continuous function of $p$ and $q$ for $(p,q)\in V$, including $(p,ap)$. 
		
		Thus, the matrices $\xA{i}{p}{q}$ are continuous functions of $p$ and $q$ in some neighborhood of any point in $W$, i. e. in all the set $W$. 
	\end{proof}


\subsection{Expression for structure matrices via a finite set of matrices $\xAA[\mu]_i$ and matrices $\hat{K}\strut^{[\gamma]}_{\hat{\mathrm{M}}}(p)$} \label{Sec04-4}                      
                        
	Consequence \ref{04:008} leads to the following statement.
	
	\begin{consequence} \label{04:0081}
		All the structure matrices $\xA{i}{p}{q}$ belonging to some $\xMclass$-class can be represented via the matrices $\xKKK[\gamma_\ast][\xMM](p)$ for some path $\gamma_\ast\in\xGL*$ and $d$ structure matrices $\xA{j}{p_\ast}{q_\ast}$ from the same $\xMclass$-class, where $(p_\ast,q_\ast)$ is some fixed pair of vectors arbitrarily chosen in the corresponding $\xMclass[2]$-class. 
	\end{consequence}
	
	Below, for simplicity, we write $\xAA_j$ instead of $\xA{j}{p_\ast}{q_\ast}$. We omit the arguments $p_\ast$ and $q_\ast$ since they are assumed being fixed. Then, all the structure matrices $\xA{i}{p}{q}$ of the same $\xMclass$-class can be represented by formula 
	\begin{equation} \label{04:009}
		\xA{n}{p}{q} = \xxij(\xKKK[\gamma_\ast][\xMM](p_\ast))^{-1}\; \xAA_m\; \xKKK[\gamma_\ast][\xMM](q_\ast)\; \xxij(\xMM^{-1})^m_n,
	\end{equation}
	where $\xMM$ is a matrix with $\det\xMM > 0$ such that
	\begin{equation} \label{04:009b}
		p = p_\ast\xMM^{-1}, \qquad q = q_\ast\xMM^{-1},
	\end{equation}
	and $\gamma$ is a path in $\xGL*$ with the innitial point $\xe$ and the terminal point $\xMM$. The vectors $p_\ast$, $q_\ast$ and matrices $\xAA_i$ are different for different $\xMclass$-classes, so below, where needed, we will mark them with special indices denoting the corresponding $\xMclass$-class, e.g. $p_\ast^{[5]}$, $q_\ast^{[3]}$, $\xAA[4_a]_j$ etc.
	
	So, the problem of constructing structure matrices reduces to the much simplier problem of finding $d$ matrices $\xAA[\mu]_i$ in each $\xMclass$-class. However, even this simplified problem remains too complex, since the number of $\xMclass$-classes is infinite. 
	
	This difficulty can be overcome using Proposition \ref{04-3:001}. It follows from this proposition that if we choose some $\bar{p}\in\xR$ such that $(\bar{p},a\bar{p})\in\xMclass*[2][4_a]$, then the matrices $\xA{i}{\bar{p}}{a\bar{p}}$ can be expressed in terms of matrices $\xA{i}{p}{q}\in\xMclass*[][5]$ by the formula 
	\begin{equation} \label{04:009a}
		\xA{i}{\bar{p}}{a\bar{p}} = \underset{(p,q)\in\xMclass*[2][5]}{\lim\limits_{(p,q)\to(\bar{p},a\bar{p})}} \xA{i}{p}{q}.
	\end{equation}
	All the other matrices $\xA{i}{p}{ap}\in\xMclass[][4_a]$ (including those that don't belong to $\xMclass*[][4_a]$) can be obtained from $\xA{i}{\bar{p}}{a\bar{p}}$ using formula \eqref{04:008a}. 
	
	It follows from this, that the structure matrices of all the $\xMclass$-classes $\xMclass[][4_a]$, $a\in\xR[1]\setminus\{0\}$ are expressed in terms of matrices $\xAA[5]_n$, as well as the structure matrices of the $\xMclass$-class $\xMclass[][5]$. Consequently, there exist only $3d$ independent matrices that are to be determined: $\xAA[2]_n$, $\xAA[3]_n$ and $\xAA[5]_n$, and all the structure matrices of all the $\xMclass$-classes are expressed in terms of these $3d$ matrices (we omit $\xAA[1]_n$, since the $\xMclass$-class $\xMclass[][1]$ contains only $d$ structure matrices, and they all are equal to zero: $\xAA[1]_i = \xA{i}{0}{0} = \xO$).


\subsection{Constraints for matrices $\xAA[\mu]_i$} \label{Sec04-5}     
	
	Thus, the problem of constructing all the set of structure matrices $\bigl\{\xA{i}{p}{q}\bigr\}_{i\in\{1,\,2,\,\ldots,\,d\}}^{p,q\in\xR}$ is reduced to a problem of choosing $3d$ matrices $\xAA[2]_n$, $\xAA[3]_n$ and $\xAA[5]_n$. These matrices should be chosen so that the structure matrices $\xA{i}{p}{q}$ defined by formula \eqref{04:009} fulfill following requirements: 
	\begin{enumerate}[label = (R\arabic*): ]
		\item Let $\mathscr{P}_\ast^{(p,q)}$ be the set of paths $\gamma\subset\xGL*$ with the initial point $\xe$ and terminal points $\xMM$ satisfying conditions \eqref{04:009b} (different paths in $\mathscr{P}_\ast^{(p,q)}$ may possess different terminal points, because conditions \eqref{04:009b} do not determine matrix $\xMM$ uniquely.). The structure matrices must be independent on the choice of the path $\gamma\in\mathscr{P}_\ast^{(p,q)}$;
		%
		%
		\item The structure matrices must possess the property \eqref{02:010b};
		\item The structure matrices must satisfy the system of functional equations \eqref{02:011}.
	\end{enumerate}
	The requirement (R3) will be examined in detail in the next section. The first two of them will be considered here.


\subsubsection{(R1): arbitrariness of the path $\gamma_\ast \in \mathscr{P}_\ast^{(p,q)}$}
	
	As mentioned above, the paths belonging to $\mathscr{P}_\ast^{(p,q)}$ may possess different terminal points. Besides, if the terminal point $\xMM$ is fixed, the set of paths with the initial point $\xe$ and the terminal point $\xMM$ consists of two homotopy classes $[\gamma_\ast]$ and $[\gamma'_\ast]$, and the matrix $\xA{n}{p}{q}$ must be independent on which one is selected. This imposes some constraints on the matrices $\xAA[\mu]_n$.
	
	
	\begin{proposition} \label{restri-0001}
		For the matrix $\xA{n}{p}{q}$ defined by formula \eqref{04:009} to be independent on the homotopy class of the path $\gamma_\ast$ (the terminal point $\xMM$ of the path $\gamma$ is fixed), it is necessary and sufficient that  
		\begin{equation} \label{restri-0002}
			\xK_1(p_\ast^{[\mu]})\; \xAA[\mu]_m\; \xK_1(q_\ast^{[\mu]}) = \xAA[\mu]_m.
		\end{equation}
	\end{proposition}
	%
	%
	\begin{proof}
		Below we omit index ``$[\mu]$'' for short.
		
		Let $\gamma_\ast$ and $\gamma'_\ast$ be two non-homotopic paths with coinciding terminal point $\xMM$, and
		\begin{equation} \label{restri-0003}
			\hat{A}^{[\gamma_\ast]}_n\,_p^q = \xxij(\xKKK[\gamma_\ast][\xMM](p_\ast))^{-1}\; \xAA_m\; 
			\xKKK[\gamma_\ast][\xMM](q_\ast)\; \xxij(\xMM^{-1})^m_n
		\end{equation}
		and
		\begin{equation} \label{restri-0003.1}
			\hat{A}^{[\gamma'_\ast]}_n\,_p^q = \xxij(\xKKK[\gamma'_\ast][\xMM](p_\ast))^{-1}\; \xAA_m\; 
			\xKKK[\gamma'_\ast][\xMM](q_\ast)\; \xxij(\xMM^{-1})^m_n.
		\end{equation}
		As follows from \eqref{03:2:022b!} and \eqref{03:2:022a!}, formula \eqref{restri-0003.1} takes the form
		\begin{equation} \label{restri-0003.2}
			\hat{A}^{[\gamma'_\ast]}_n\,_p^q = \xxij(\xKKK[\gamma_\ast][\xMM](p_\ast))^{-1}\; \xK_1(p_\ast) \xAA_m\; 
			\xK_1(q_\ast)\; \xKKK[\gamma_\ast][\xMM](q_\ast)\; \xxij(\xMM^{-1})^m_n.
		\end{equation}
		The independence of $\xA{n}{p}{q}$ on the homotopy class $[\gamma_*]$ means that 
		\begin{equation} \label{restri-0003.3}
			\hat{A}^{[\gamma_\ast]}_n\,_p^q = \hat{A}^{[\gamma'_\ast]}_n\,_p^q.
		\end{equation}
		Comparing \eqref{restri-0003} and \eqref{restri-0003.2}, we see that eq. \eqref{restri-0003.3} is equivalent to eq. \eqref{restri-0002}.
	\end{proof}
	
	
	
	\begin{proposition} \label{restri-0005}
		In order the matrix $\xA{n}{p}{q}$ defined by formula \eqref{04:009} to be independent on the choice of the path $\gamma\in\mathscr{P}_\ast^{(p,q)}$, it is necessary and sufficient that the equality \eqref{restri-0002} holds together with the equalities
		\begin{equation} \label{restri-0007}
			- \xxij(\xMN)^i_j\; \xB_i^j(p_\ast^{[2]})\; \xAA[2]_k
			- \xAA[2]_k\; \cdot\; i\xxij(\xMN)^i_j\; \hat{\mathcal{B}}_i^j
			+ \xAA[2]_n\; \xxij(\xMN)^n_k = 0.
		\end{equation}
		\begin{equation} \label{restri-0008}
			i\xxij(\xMN)^i_j\; \hat{\mathcal{B}}_i^j\; \xAA[3]_k
			+ \xAA[3]_k\; \xxij(\xMN)^i_j\; \xB_i^j(q_\ast^{[3]})
			+ \xAA[3]_n\; \xxij(\xMN)^n_k = 0.
		\end{equation}
		\begin{equation} \label{restri-0006}
			- \xxij(\xMN)^i_j\; \xB_i^j(p_\ast^{[5]})\; \xAA[5]_k
			+ \xAA[5]_k\; \xxij(\xMN)^i_j\; \xB_i^j(q_\ast^{[5]})
			+ \xAA[5]_n\; \xxij(\xMN)^n_k = 0.
		\end{equation}
		In these equations $\xMN$ means an arbitrary matrix such that 
		$p_\ast^{[\mu]}\,\xMN = 0$ and $q_\ast^{[\mu]}\,\xMN = 0$. 
	\end{proposition}
	%
	%
	\begin{proof} $\,$
		
		1. Let $\xMN(t)$, $t\in[0,1]$ be a matrix depending on $t$ (not necessarily continuously) such that $p_\ast\,\xMN(t) = 0$ and $q_\ast\,\xMN(t) = 0$ for all $t$. Let $\eta$ be a path in $\xGL*$:
		\begin{equation} \label{restri-0009}
			\eta: \quad [0,1]\to\xGL*, \quad t \mapsto \xMH(t), \quad \xMH(0) = \xe, \quad 
			\frac{d\xMH}{dt}(t) = \xMN(t)\,\xMH(t).
		\end{equation}
		Then $p_\ast\xMH(t) = p_\ast$ and $q_\ast\xMH(t) = q_\ast$.
		
		For the path $\eta$, \eqref{04:2:015} takes the form
		\begin{equation} \label{restri-0010}
			\xxij(\xKK[\eta](t,p_\ast))^{-1}\; \xAA_m\; \xKK[\eta](t,q_\ast)\; \xxij(\xMH^{-1}(t))^m_n = \xAA_n,
		\end{equation}
		or
		\begin{equation} \label{restri-0011}
			\xKK[\eta](t,p_\ast)\; \xAA_n\; \xxij(\xKK[\eta](t,q_\ast))^{-1}\; \xxij(\xMH(t))^n_m = \xAA_m.
		\end{equation}
		Recall that $\xKK[\eta](0,p) = \xe$. Then, eq. \eqref{restri-0011} is equivalent to
		\begin{equation} \label{restri-0011.5}
			\frac{d}{dt} \left\{
			\xKK[\eta](t,p_\ast)\; \xAA_n\; \xxij(\xKK[\eta](t,q_\ast))^{-1}\; \xxij(\xMH(t))^n_m 
			\right\} = 0.
		\end{equation}
		Taking the derivative in the left-hand side and multiplying by $\xxij(\xKK[\eta](t,p_\ast))^{-1}$ on the left, by $\xKK[\eta](t,q_\ast)$ on the right and by $\xxij(\xMH^{-1}(t))^m_k$ and taking the sum over $m$, we obtain
		\begin{equation} \label{restri-0012}
			\begin{array}{c} \displaystyle
				\xAA_n\; \xxij(\xMN(t))^n_k
				+ \xxij(\xKK[\eta](t,p_\ast))^{-1}\; \xdd{}{t}\xKK[\eta](t,p_\ast)\; \xAA_k -
			\vspace{10pt} \\ \displaystyle
				- \xAA_k\; \xxij(\xKK[\eta](t,q_\ast))^{-1}\; \xdd{}{t}\xKK[\eta](t,q_\ast) = 0.
			\end{array}
		\end{equation}
		Since $(p_\ast,q_\ast)\in\xMclass*[2][\mu]$, eqs. \eqref{03:2:061} and \eqref{03:3e5-2} are correct. Due to these equalities, we get
		\begin{equation} \label{restri-0013}
			\xxij(\xKK[\eta](t,p_\ast))^{-1}\; \xdd{}{t}\xKK[\eta](t,p_\ast) =
			\left\{ \begin{array}{lcr} \displaystyle
				- \xxij(\xMN(t))^i_j\; \xB_i^j(p_\ast) & \text{ for } & p_\ast \neq 0,
			\vspace{10pt} \\ \displaystyle
				i \xxij(\xMN(t))^i_j\; \hat{\mathcal{B}}_i^j & \text{ for } & p_\ast = 0.
			\end{array} \right.
		\end{equation}
		Recall that
		\begin{itemize}
			\item[-] $(p_\ast,q_\ast)\in\xMclass*[2][2] \quad \Rightarrow \quad p_\ast \neq 0,\; q_\ast    = 0$,
			\item[-] $(p_\ast,q_\ast)\in\xMclass*[2][3] \quad \Rightarrow \quad p_\ast    = 0,\; q_\ast \neq 0$,
			\item[-] $(p_\ast,q_\ast)\in\xMclass*[2][5] \quad \Rightarrow \quad p_\ast \neq 0,\; q_\ast \neq 0$.
		\end{itemize}
		So, we see that eq. \eqref{restri-0012} is equivalent to one of equations \eqref{restri-0007}, \eqref{restri-0008} or \eqref{restri-0006} dependingly on $p_\ast$ and $q_\ast$ (as denoted in these equations by upper indices ``$[\mu]$'').
		
		2. Let us prove that that eqs. \eqref{restri-0007} --- \eqref{restri-0006} and \eqref{restri-0002} are equivalent to the requirement that the formula \eqref{04:009} is independent on what path $\gamma \in \mathscr{P}_\ast^{(p,q)}$ is chosen.
		
		Let $\eta$ be a path defined according to \eqref{restri-0009}, and let $\xMM_1 = \xMM\xMH$ (here $\xMH = \xMH(1)$). 
		
		Let $\gamma_{\ast1}$ and $\gamma'_{\ast1}$ be two arbitrary non-homotopic paths with the terminal point $\xMM_1$. These paths, as well as the path $\gamma_\ast$, belong to $\mathscr{P}_\ast^{(p,q)}$, but the possess the other terminal point. Let us show that the structure matrices defined by formula \eqref{04:009} for the paths $\gamma_{\ast1}$ and $\gamma'_{\ast1}$ coincide with that for the path $\gamma_\ast$.
		
		Denote these matrices as $\hat{A}^{(1)}_n\,_p^q$ and $\hat{A}^{(1')}_n\,_p^q$:
		\begin{equation} \label{restri-0014}
			\hat{A}^{(1)}_n\,_p^q = \xxij(\xKKK[\gamma_{\ast1}][\xMM_1](p_\ast))^{-1}\; \xAA_m\; \xKKK[\gamma_{\ast1}][\xMM_1](q_\ast)\; \xxij(\xMM_1^{-1})^m_n,
		\end{equation}
		\begin{equation} \label{restri-0015}
			\hat{A}^{(1')}_n\,_p^q = \xxij(\xKKK[\gamma'_{\ast1}][\xMM_1](p_\ast))^{-1}\; \xAA_m\; \xKKK[\gamma'_{\ast1}][\xMM_1](q_\ast)\; \xxij(\xMM_1^{-1})^m_n.
		\end{equation}
		According to the condition of this proposition, \eqref{restri-0002} holds. So, due to Proposition \ref{restri-0001}, $\hat{A}^{(1')}_n\,_p^q = \hat{A}^{(1)}_n\,_p^q$.
		
		One of two passes $\gamma_{\ast1}$ and $\gamma'_{\ast1}$ is isotopic to $\overline{\gamma_\ast\eta}$. So, one of eqs. \eqref{restri-0014} and \eqref{restri-0015} takes the form
		\begin{equation} \label{restri-0016}
			\hat{A}^{(1)}_n\,_p^q = \xxij(\xKKK[\overline{\gamma_\ast\eta}][\xMM\xMH](p_\ast))^{-1}\; \xAA_m\; 
			\xKKK[\overline{\gamma_\ast\eta}][\xMM\xMH](q_\ast)\; 
			\xxij(\xMH^{-1})^m_l\; \xxij(\xMM^{-1})^l_n.
		\end{equation}
		Due to \eqref{03:2:022a}, this expression can be reduced to the form
		\begin{equation} \label{restri-0017}
			\hat{A}^{(1)}_n\,_p^q = \xxij(\xKKK[\gamma_\ast][\xMM](p_\ast))^{-1}\; \left\{
			\xxij(\xKKK[\eta][\xMH](p_\ast))^{-1}\; \xAA_m\; \xKKK[\eta][\xMH](q_\ast) \xxij(\xMH^{-1})^m_l
			\right\}\; \xKKK[\gamma_\ast][\xMM](q_\ast)\; \xxij(\xMM^{-1})^l_n.
		\end{equation}
		Equalities \eqref{restri-0007} --- \eqref{restri-0006} are equivalent to that the expression in curly brackets is $\xAA_l$ --- see the first part of this proof. This immediately means that $\hat{A}^{(1)}_n\,_p^q = \xA{n}{p}{q}$.
	\end{proof}
		
	
\subsubsection{(R2): Property (\ref{02:010b})}

	\begin{proposition} \label{restri-0018}
		Among all the equalities $\bigl\{\xA{i}{p}{p} = p_i\xE\bigr\}_{i\in\{1,\,2,\,\ldots,\,d\}}^{p\in\xR}$ only $d$ are independent.
	\end{proposition}
	%
	%
	\begin{proof}
		Let $\bar{p}\in\xRR$, and let $\beta$ be a path such that
		\begin{equation} \label{restri-0018.2}
			\beta: \quad [0,1) \to \xGL*, \quad t \mapsto \xMN(t), \quad \xMN(0) = \xe, \quad 
			\lim\limits_{t\to 1} p^{[5]}_\ast \xMN^{-1}(t) = 
			\lim\limits_{t\to 1} q^{[5]}_\ast \xMN^{-1}(t) = \bar{p}.
		\end{equation}
		Denote $p(t) = p^{[5]}_\ast\,\xMN^{-1}(t)$, $q(t) = q^{[5]}_\ast\,\xMN^{-1}(t)$, and
		\begin{equation} \label{restri-0018.1}
			\xA{n}{p(t)}{q(t)} = \xxij(\xKK[\beta](t,p^{[5]}_\ast))^{-1}\; \xAA[5]_m\; \xKK[\beta](t,q^{[5]}_\ast)\; 
			\xxij(\xMN^{-1}(t))^m_n.
		\end{equation}
		Then, according to \eqref{04:009} and \eqref{04:009a},
		\begin{equation} \label{restri-0019}
			\lim\limits_{t\to 1} \xA{n}{p(t)}{q(t)} = \bar{p}_n\xE.
		\end{equation}
		
		Let $\xM$ be an arbitrary matrix ($\det\xM > 0$) such that $\bar{p}' = \bar{p}\xM^{-1}$, and $[\gamma]$ is a homotopy class of paths with the initial point $\xe$ and the terminal point $\xM$. Then, due to \eqref{04:008a},
		\begin{equation} \label{restri-0020}
			\xA{n}{p'(t)}{q'(t)} = 
			\xxij(\xKKK(p(t)))^{-1}\;\xA{m}{p}{q}\;\xKKK(q(t))\; \xxij(\xM^{-1})^m_n,
		\end{equation}
		where $p'(t) = p(t)\,\xM^{-1}$, $q'(t) = q(t)\,\xM^{-1}$. Substituting here \eqref{restri-0018.1}, due to \eqref{03:2:022a} we get
		\begin{equation} \label{restri-0021}
			\xA{n}{p'(t)}{q'(t)} = \xxij(\xKK[\beta'](t,p^{[5]}_\ast))^{-1}\; \xAA[5]_m\; 
			\xKK[\beta'](t,q^{[5]}_\ast)\; 	\xxij({\xMN'}^{-1}(t))^m_n,
		\end{equation}
		where $\beta' = \overline{\gamma\beta}$ and $\xMN'(t) = \xM\xMN(t)$. Evidently,
		\begin{equation} \label{restri-0022}
			\lim\limits_{t\to 1} \xA{n}{p'(t)}{q'(t)} = \bar{p}_m\,\xxij(\xM^{-1})^m_n\,\xE = \bar{p}'_n\xE .
		\end{equation}
		Thus, form eq. \eqref{restri-0019} for some fixed $p$ follow eq. \eqref{restri-0019} for all $p'$. This proves the statement of this proposition.
	\end{proof}
		
	
	So, we see that the requirements (R1) and (R2) generate a finite number of constraints for the matrices $\xAA_n$. The requirement (R3) is considered in the next section.


\section{Reducing the system of functional equations for the structure matrices to a finite set of conditions} \label{Sec05}

	In this section we show that system of equations \eqref{02:011} can be reduced to a finite set of conditions. For this purpose we use the fact that the equations of system \eqref{02:011} can be transformed to each other by means of the matrix $\xK^{[\gamma]}_\xM(p)$ (it will be obtained below from the relation \eqref{04:2:015}) and the properties of continuity of the structure matrices.


\subsection{Relations between equations of system (\ref{02:011})} \label{Sec05-1}

	Let us introduce matrices
	\begin{equation} \label{05::001}
		\begin{array}{c} \displaystyle
			\hat{F}_{ij}(p,\Delta,\Delta') = 
			\xA{i}{p}{p+\Delta}\,\xA{j}{p+\Delta}{p+\Delta+\Delta'} 
			- \xA{j}{p}{p+\Delta'}\,\xA{i}{p+\Delta'}{p+\Delta+\Delta'} -
		\vspace{10pt} \\ \displaystyle 
			- \Delta_j\,\xA{i}{p}{p+\Delta+\Delta'} + \Delta'_i\,\xA{j}{p}{p+\Delta+\Delta'}.
		\end{array}
	\end{equation}
	These matrices are treated as functions of points $(p,\Delta,\Delta')$ of the space $\xR\times\xR\times\xR$ numbered with the pair of indices $(i,j)$, $i,j\in\{1,2,\ldots,d\}$: $~\hat{F}_{ij}(p,\Delta,\Delta'): ~\xR\times\xR\times\xR \to \mathrm{Mat}_{\xm\times\xm}(\mathbb{C})$. They possess the property of symmetry
	\begin{equation} \label{05::003}
		\hat{F}_{ij}(p,\Delta,\Delta') = - \hat{F}_{ji}(p,\Delta',\Delta).
	\end{equation}
	Then, system of equations \eqref{02:011} takes the form
	\begin{equation} \label{05::002}
		\hat{F}_{ij}(p,\Delta,\Delta') = \xO.
	\end{equation}


	\begin{proposition} \label{05::004}
		Let $(p,\Delta,\Delta')$ and $(\bar{p},\bar{\Delta},\bar{\Delta}')$ be two triples of vectors which belong to the same $\xMclass[3]$-class. Let $\xM$ be a matrix with the positive determinant such that $p = \bar{p}\,\xM^{-1}$, $\Delta = \bar{\Delta}\,\xM^{-1}$ and $\Delta' = \bar{\Delta}'\,\xM^{-1}$. Then
		\begin{equation} \label{05::005}
			\hat{F}_{ij}(p,\Delta,\Delta') = \xij{\xM^{-1}}{m}{i} \xij{\xM^{-1}}{n}{j}
			\xij{\xK^{[\gamma]}_\xM(\bar{p})}{-1}{}\, \hat{F}_{mn}(\bar{p},\bar{\Delta},\bar{\Delta}')\,
			\xK^{[\gamma]}_\xM(\bar{p}+\bar{\Delta}+\bar{\Delta}'),
		\end{equation}
		where $\gamma$ is a path in $\xGL*$ with the initial point $\xe$ and the terminal point $\xM$. 
	\end{proposition}
	%
	%
	\begin{proof}
		Using eq. \eqref{04:008a}, we can transform $\hat{F}_{ij}(p,\Delta,\Delta')$ to the form
		\begin{equation} \label{05::006}
			\begin{array}{c} \displaystyle
				\hat{F}_{ij}(p,\Delta,\Delta') =
				\xij{\xK^{[\gamma]}_\xM(\bar{p})}{-1}{}\; 
				\xA{m}{\bar{p}}{\bar{p}+\bar{\Delta}}\; 
				\xK^{[\gamma]}_\xM(\bar{p}+\bar{\Delta})\;
				\xij{\xM^{-1}}{m}{i} \times
			\vspace{10pt} \\ \displaystyle \qquad \times
				\xij{\xK^{[\gamma]}_\xM(\bar{p}+\bar{\Delta})}{-1}{}\; 
				\xA{n}{\bar{p}+\bar{\Delta}}{\bar{p}+\bar{\Delta}+\bar{\Delta}'}\; 
				\xK_\xM^{[\gamma]}(\bar{p}+\bar{\Delta}+\bar{\Delta}')\; 
				\xij{\xM^{-1}}{n}{j} -
			\vspace{10pt} \\ \displaystyle
				- \xij{\xK^{[\gamma]}_\xM(\bar{p})}{-1}{}\; 
				\xA{n}{\bar{p}}{\bar{p}+\bar{\Delta}'}\; 
				\xK^{[\gamma]}_\xM(\bar{p}+\bar{\Delta}')\; 
				\xij{\xM^{-1}}{n}{j} \times
			\vspace{10pt} \\ \displaystyle \qquad \times
				\xij{\xK^{[\gamma]}_\xM(\bar{p}+\bar{\Delta}')}{-1}{}\; 
				\xA{m}{\bar{p}+\bar{\Delta}'}{\bar{p}+\bar{\Delta}+\bar{\Delta}'}\; 
				\xK^{[\gamma]}_\xM(\bar{p}+\bar{\Delta}+\bar{\Delta}')\; 
				\xij{\xM^{-1}}{m}{i} -
			\vspace{10pt} \\ \displaystyle -
				\bar{\Delta}_n\,\xij{\xM^{-1}}{n}{j} \times 
				\xij{\xK^{[\gamma]}_\xM(\bar{p})}{-1}{}\; 
				\xA{m}{\bar{p}}{\bar{p}+\bar{\Delta}+\bar{\Delta}'}\;
				\xK^{[\gamma]}_\xM(\bar{p}+\bar{\Delta}+\bar{\Delta}')\; 
				\xij{\xM^{-1}}{m}{i} +
			\vspace{10pt} \\ \displaystyle \qquad
				+ \bar{\Delta}'_m\,\xij{\xM^{-1}}{m}{i} \times 
				\xij{\xK^{[\gamma]}_\xM(\bar{p})}{-1}{}\; 
				\xA{n}{\bar{p}}{\bar{p}+\bar{\Delta}+\bar{\Delta}'}\;
				\xK^{[\gamma]}_\xM(\bar{p}+\bar{\Delta}+\bar{\Delta}')\; 
				\xij{\xM^{-1}}{n}{j}.
			\end{array}
		\end{equation}
		This equation reduces to the form 
		\begin{equation} \label{05::007}
			\begin{array}{c} \displaystyle
				\hat{F}_{ij}(p,\Delta,\Delta') =
				\xij{\xM^{-1}}{m}{i}\, \xij{\xM^{-1}}{n}{j}\; 
				\xij{\xK^{[\gamma]}_\xM(\bar{p})}{-1}{} \times 
			\vspace{10pt} \\ \displaystyle \times
				\Bigl( 
				\xA{m}{\bar{p}}{\bar{p}+\bar{\Delta}}\; 
				\xA{n}{\bar{p}+\bar{\Delta}}{\bar{p}+\bar{\Delta}+\bar{\Delta}'} - 
				\xA{n}{\bar{p}}{\bar{p}+\bar{\Delta}'}\;
				\xA{m}{\bar{p}+\bar{\Delta}'}{\bar{p}+\bar{\Delta}+\bar{\Delta}'} -
			\vspace{10pt} \\ \displaystyle -
				\bar{\Delta}_n\, \xA{m}{\bar{p}}{\bar{p}+\bar{\Delta}+\bar{\Delta}'} +
				\bar{\Delta}'_m\, \xA{n}{\bar{p}}{\bar{p}+\bar{\Delta}+\bar{\Delta}'}
				\Bigr) \xK^{[\gamma]}_\xM(\bar{p}+\bar{\Delta}+\bar{\Delta}')
			\end{array}
		\end{equation}
		that is equivalent to \eqref{05::005}. 
	\end{proof}


	\begin{consequence} \label{05::010}
		If system of equations \eqref{02:011} holds for some triple $(p,\Delta,\Delta')$, it also holds for all the $\xMclass$-related triples. In other words, all the subsystems of equations \eqref{02:011}, for which the triples of vectors $(p,\Delta,\Delta')$ belong to the same $\xMclass[3]$-class, are equivalent.
	\end{consequence}
	
	Here and below, by the term ``subsystem of equations \eqref{02:011}'' we mean the subset of equations \eqref{02:011} for fixed $p$, $\Delta$ and $\Delta'$ and all pairs of indices $(i,j)$. Every subsystem consists of $d^2$ equations corresponding to the same triple $(p,\Delta,\Delta')$. We say that the subsystems are $\xMclass$-related, if their triples $(p,\Delta,\Delta')$ belong to the same $\xMclass[3]$-class. So, Consequence \ref{05::010} means that all the $\xMclass$-related subsystems of eqs. \eqref{02:011} are equivalent.
	
	
	Consequence \ref{05::010} reduces the number of independent equations in system \eqref{02:011}. However, the number of $\xMclass_3$-classes is infinite, therefore, the number of independent equations remains infinite. 
	
	This difficulty can be overcome by taking into account properties of continuity of matrices $\hat{F}_{ij}(p,\Delta,\Delta')$ which follow from the properties of continuity of the structure matrices. This question is discussed below.


\subsection{Properties of continuity of matrices $\hat{F}_{ij}(p,\Delta,\Delta')$} \label{Sec05-2}
	
	Here the triples of vectors $(p,\Delta,\Delta')$ are considered as points in the space $\xR\times\xR\times\xR$, and $\xMclass[3]$-classes are the subsets of this space. $\xMclass[3]$-classes do not intersect and completely cover the space $\xR\times\xR\times\xR$.
	
	
	\begin{definition} \label{05::010a}
		A $\xMclass[3]$-class $\xMclass[3][\mu]$ is the \textit{surrounding} for a point $(p,\Delta,\Delta')$ if in any punctured neighborhood $V\subset\xR\times\xR\times\xR$ of the point $(p,\Delta,\Delta')$ there exists a point $(\tilde{p},\tilde{\Delta},\tilde{\Delta}') \in \xMclass[3][\mu]$. The point $(p,\Delta,\Delta')$ is \textit{surrounded} by the $\xMclass[3]$-class $\xMclass[3][\mu]$.
	\end{definition}
	
	This definition obviously implies that any neighborhood $V$ of the point $(p,\Delta,\Delta')$ contains infinite number of points of the surrounding $\xMclass[3]$-class. Note that a point may be surrounded by more then one $\xMclass[3]$-classes simultaneously.
	
	
	\begin{proposition} \label{05::011+2}
		Let equations \eqref{02:011} be fulfilled in some point $(p_0,\Delta_0,\Delta'_0) \in \xMclass[3][\mu_0]$, and let the functions $\hat{F}_{ij}(p,\Delta,\Delta')$ be continuous in some neighbourhoods of points $(p_1,\Delta_1,\Delta'_1) \in \xMclass[3][\mu_1]$, $~(p_2,\Delta_2,\Delta'_2) \in \xMclass[3][\mu_2]$, $\ldots$, $~(p_s,\Delta_s,\Delta'_s) \in \xMclass[3][\mu_s]$ surrounded by the $\xMclass[3]$-class $\xMclass[3][\mu_0]$. Then, equations \eqref{02:011} are fulfilled in all the points belonging to the set $\xMclass[3][\mu_0] \cup \xMclass[3][\mu_1] \cup \xMclass[3][\mu_2] \cup \ldots \cup \xMclass[3][\mu_s]$.
	\end{proposition}
	%
	%
	\begin{proof}
		1) From Consequence \ref{05::010} it follows that equations \eqref{02:011} are fulfilled in all the points of the $\xMclass[3]$-class $\xMclass[3][\mu_0]$.
		
		2) In any neighbourhood of the point $(p_1,\Delta_1,\Delta'_1)$ there exist an infinite number of points of the $\xMclass[3]$-class $\xMclass[3][\mu_0]$, and in every of these points $\hat{F}_{ij}(p,\Delta,\Delta') = 0$. Thus, one can distinguish a sequence of points belonging to $\xMclass[3][\mu_0]$ and converging to the point $(p_1,\Delta_1,\Delta'_1)$. In every point of this sequence $\hat{F}_{ij}(p,\Delta,\Delta') = 0$. Then, the continuity of the functions $\hat{F}_{ij}(p,\Delta,\Delta')$ leads to the equality $\hat{F}_{ij}(p_1,\Delta_1,\Delta'_1) = 0$.
		
		3) This means that $\hat{F}_{ij}(p,\Delta,\Delta') = 0$ in all the points of the $\xMclass[3]$-class $\xMclass[3][\mu_1]$, due to Consequence \ref{05::010}.
		
		\medskip
		
		The same is correct for $(p_2,\Delta_2,\Delta'_2) \in \xMclass[3][\mu_2]$, ..., $(p_s,\Delta_s,\Delta'_s) \in \xMclass[3][\mu_s]$. This leads to the conclusion that $\hat{F}_{ij}(p,\Delta,\Delta') = 0$ in all the points of the set $\xMclass[3][\mu_0] \cup \xMclass[3][\mu_1] \cup \xMclass[3][\mu_2] \cup \ldots \cup 	\xMclass[3][\mu_s]$.
	\end{proof}
	
	
	\bigskip
	
	Based on Proposition \ref{05::011+2}, we can formulate an algorithm for extracting a set of independent equations from the system of equations \eqref{02:011}:
	
	\begin{enumerate} [label=\arabic*:]
		\item we divide $\xR\times\xR\times\xR$ into regions of continuity of functions $\hat{F}_{ij}(p,\Delta,\Delta')$;
		\item in each region of continuity we find $\xMclass[3]$-classes such that each point is surrounded by at least one of them; 
		\item in each of the surrounding $\xMclass[3]$-classes, we select one point. The fulfillment of system of equations \eqref{02:011} in the selected points ensures that this system of equations is fulfilled at all points of the region of continuity. 
	\end{enumerate}
	
	As a result, we obtain a finite set of independent subsystems of eqs. \eqref{02:011} that ensure the fulfillment of system of equations \eqref{02:011} in all the space $\xR\times\xR\times\xR$. 
	
	
	\bigskip
		
	For the purpose to devide the space $\xR\times\xR\times\xR$ into the regions of continuity of the functions $\hat{F}_{ij}(p,\Delta,\Delta')$, we use the continuity properties of the structure matrices.
	
	In the previous section we found that the structure matrices $\xA{i}{p}{q}$ are continuous functions of points $(p,q)$ of the space $\xR\times\xR$ in the following subsets%
		\footnote{The subset $\xMclass*[2][1]$ is excluded since $(p,q)\in\xMclass*[2][1] \Rightarrow p = 0, q = 0$, and $\xA{i}{p}{q} = \xA{i}{0}{0} = 0$.}:
	\begin{itemize}
		\item in the subset $\xMclass*[2][5]\cup\bigcup\limits_{a\in\xR[1]\setminus\{0\}} \xMclass*[2][4_a] = \xRR\times\xRR$,
		\item in the subset $\xMclass*[2][2]$ where $p\in\xRR$ and $q = 0$,
		\item in the subset $\xMclass*[2][3]$ where $p = 0$ and $q\in\xRR$
	\end{itemize}
	(see Propositions \ref{04-3:000} and \ref{04-3:001}). Unfortunately, these subsets do not cover the space $\xR\times\xR$ completely. As follows, we can say nothing about the continuity of the structure matrices for the case when $p$ or $q$ (or both) belong to $\Omega$. Consequently, we cannot obtain the total information about the continuity properties of the functions $\hat{F}_{ij}(p,\Delta,\Delta')$ on all the space $\xR\times\xR\times\xR$, that prevent us to carry out our algorithm. The solution of this problem is to apply our algorithm not for all the space $\xR\times\xR\times\xR$, but for its subset $\mathscr{G}_0$ such that $(p,\Delta,\Delta')\in\mathscr{G}_0$ $\;\Leftrightarrow\;$ $p$, $\;p+\Delta$, $\;p+\Delta'$, $\;p+\Delta+\Delta'$ $\in\xRR_0$. This ensures that each structure matrix in the expression \eqref{05::001} belongs to one of the regions of continuity. Further, at the end of this subsection, we show that this result can be extended to all the space $\xR\times\xR\times\xR$, i. e.  the obtained set of independent subsystems imply the fulfillment of system of equations \eqref{02:011} on the subset $\mathscr{Q} = (\xR\times\xR\times\xR) \setminus \mathscr{G}_0$ as well.
	
	
	\bigskip
	
	\textit{Region I:} All the four vectors $p$, $p+\Delta$, $p+\Delta'$, $p+\Delta+\Delta'$ belong to $\xRR$.
	
	The points of this region are the triples of vectors $(p,\Delta,\Delta')$%
		\footnote{Here and below the vectors that are not denoted by ``0'' are assumed being non-zero.}
	belonging to different $\xMclass[3]$-classes. The vectors of these triples can be linearly independent or complanar. 
		
	For $d > 3$ all the triples of non-complanar (i. e. linearly independent) vectors are $\xMclass$-related. The $\xMclass[3]$-class consisting of them is surrounding for all the other points of the region (i. e. for all the triples of complanar vectors). Hence, according to Proposition \ref{05::011+2}, there is one independent subsystem of eqs. \eqref{02:011} in Region I. This subsystem contains the equations written for a single triple of non-complanar vectors. These three vectors can be chosen arbitrarily%
		\footnote{Certainly, taking into account the restriction $(p,\Delta,\Delta')\in\mathscr{G}_0$. This restriction is assumed everywhere unless stated otherwise.}.
	
	For $d = 3$ the situation is a little more complicated. The triples of non-complanar vectors are devided into two different $\xMclass[3]$-classes, one consisting of the ``left'' triples and the other consisting of the ``right'' triples. These two $\xMclass[3]$-classes are surrounding for all the other points of the region. Hence, there are two independent subsystems of eqs. \eqref{02:011} for Region I, written for two arbitrarily chosen triples of vectors, one being the ``left'' one and the other being the ``right'' one.
	
		
	\medskip
	
	\textit{Region II:} $p = 0$ and $p+\Delta,\, p+\Delta',\, p+\Delta+\Delta' \in \xRR$.
	
	The points of this region are the triples of vectors $(0,\Delta,\Delta')$, and the system of equations 	\eqref{02:011} in this region takes the form
	\begin{equation} \label{05::013}
		\xA{i}{0}{\Delta}\,\xA{j}{\Delta}{\Delta+\Delta'} 
		- \xA{j}{0}{\Delta'}\,\xA{i}{\Delta'}{\Delta+\Delta'} 
		- \Delta_j\,\xA{i}{0}{\Delta+\Delta'} 
		+ \Delta'_i\,\xA{j}{0}{\Delta+\Delta'} = 0.
	\end{equation}
	The triples for which the vectors $\Delta$ and $\Delta'$ are linearly independent form the $\xMclass[3]$-class being surrounding for all the other points of this region (i. e. for the triples of type $(0,\Delta,a\Delta')$, $a\neq 0$). Thus, there is one independent subsystem of eqs. \eqref{02:011} in Region II, that consists of equations \eqref{05::013} written for two linearly independent vectors $\Delta$ and $\Delta'$. These two vectors can be chosen arbitrarily.  
	
	
	\medskip
	
	\textit{Region III:} $p+\Delta = 0$, but $p,\, p+\Delta',\, p+\Delta+\Delta'  \in \xRR$.
	
	The points of this region are the triples of vectors $(p,-p,\Delta')$. The system \eqref{02:011} in this region takes the form
	\begin{equation} \label{05::014}
		\xA{i}{p}{0}\,\xA{j}{0}{\Delta'} 
		- \xA{j}{p}{p+\Delta'}\,\xA{i}{p+\Delta'}{\Delta'} 
		+ p_j\,\xA{i}{p}{\Delta'} 
		+ \Delta'_i\,\xA{j}{p}{\Delta'} = 0.
	\end{equation}
	The triples with linearly independent $p$ and $\Delta'$ form the $\xMclass[3]$-class which is surrounding for all the other points of this region (i. e. for the triples of type $(p,-p,ap)$, $a\neq 0$). Thus, there exists one independent subsystem of eqs. \eqref{02:011} in Region III. It consists of equations \eqref{05::014} written for two arbitrarily chosen linearly independent vectors $p$ and $\Delta'$.
	
	
	\medskip
	
	\textit{Region IV:} $p+\Delta' = 0$, but $p,\, p+\Delta,\, p+\Delta+\Delta'  \in \xRR$.
	
	In this region the function $\hat{F}_{ij}(p,\Delta,\Delta')$ reduces to the function of two vectors: $\hat{\mathcal{F}}_{ij}(p,\Delta) = \hat{F}_{ij}(p,\Delta,-p) = -\hat{F}_{ji}(p,-p,\Delta)$ due to the symmetry of the function $\hat{F}_{ij}(p,\Delta,\Delta')$. Thus, the result which we obtain considering this region coincides with that obtained for Region III.

	
	\medskip
	
	\textit{Region V:} $p+\Delta+\Delta' = 0$, but $p,\, p+\Delta,\, p+\Delta'  \in \xRR$.
	
	The points of this region are the triples of vectors $(-\Delta-\Delta',\Delta,\Delta')$, and system \eqref{02:011} possesses the form
	\begin{equation} \label{05::015}
		\xA{i}{-\Delta-\Delta'}{-\Delta'}\,\xA{j}{-\Delta'}{0} 
		- \xA{j}{-\Delta-\Delta'}{-\Delta}\,\xA{i}{-\Delta}{0} 
		- \Delta_j\,\xA{i}{-\Delta-\Delta'}{0} 
		+ \Delta'_i\,\xA{j}{-\Delta-\Delta'}{0} = 0.
	\end{equation}
	The triples with linearly independent vectors $\Delta$ and $\Delta'$ form an $\xMclass[3]$-class that is surrounding for all the other points of this region (triples of type $(-(a+1)\Delta,\Delta,a\Delta)$, $a\neq 0$). Hence, there is one independent subsystem of eqs. \eqref{02:011}. It consists of equations \eqref{05::015} written for two arbitry linearly independent vectors $\Delta$ and $\Delta'$.
	
	
	\medskip
	
	\textit{Region VI:} $p = p+\Delta = 0$, but $p+\Delta',\, p+\Delta+\Delta'  \in \xRR$.
	
	This region consists of all the triples of vectors $(0,0,\Delta')$. All these triples belong to the same 	$\xMclass[3]$-class. System of equations \eqref{02:011} in this region takes the form
	\begin{equation} \label{05::016}
		\xA{i}{0}{0}\,\xA{j}{0}{\Delta'} - \xA{j}{0}{\Delta'}\,\xA{i}{\Delta'}{\Delta'}
		+ \Delta'_i\,\xA{j}{0}{\Delta'} = 0.
	\end{equation}
	Since $\xA{i}{0}{0} = \xO$ and $\xA{i}{\Delta'}{\Delta'} = \Delta'_i\,\xE$, this system of equations holds identically.


	\medskip

	\textit{Region VII:} $p = p+\Delta' = 0$, but $p+\Delta,\, p+\Delta+\Delta'  \in \xRR$.

	This region consists of the triples of vectors of type $(0,\Delta,0)$. All these triples belong to the same $\xMclass[3]$-class. System of equations \eqref{02:011} in this region is similar to \eqref{05::016}, and it also holds identically.


	\medskip

	\textit{Region VIII:} $p = p+\Delta+\Delta' = 0$, but $p+\Delta,\, p+\Delta' \in \xRR$.

	This region consists of the triples of vectors of type $(0,\Delta,-\Delta)$. System of equations \eqref{02:011} in this region takes the form
	\begin{equation} \label{05::017}
		\xA{i}{0}{\Delta}\,\xA{j}{\Delta}{0} - \xA{j}{0}{-\Delta}\,\xA{i}{-\Delta}{0} = 0.
	\end{equation}
	Since all the triples of this region belong to the same $\xMclass[3]$-class, all the subsystems of eqs. \eqref{02:011} in this region are equivalent, and anyone of these subsystems can be taken as an independent.


	\medskip

	\textit{Region IX:} $p+\Delta = p+\Delta' = 0$, but $p,\, p+\Delta+\Delta'  \in \xRR$.

	This region consists of the triples of vectors of type $(p,-p,-p)$. System of equations \eqref{02:011} in this region takes the form
	\begin{equation} \label{05::018}
		\xA{i}{p}{0}\,\xA{j}{0}{-p} - \xA{j}{p}{0}\,\xA{i}{0}{-p} 
		+ p_j\,\xA{i}{p}{-p} - p_i\,\xA{j}{p}{-p} = 0.
	\end{equation}
	All the triples of vectors in this region belong to the same $\xMclass[3]$-class. Hence, all the subsystems of eqs. \eqref{02:011} in this region are equivalent, and any of then can be taken as an independent.


	\medskip

	\textit{Region X:} $p+\Delta = p+\Delta+\Delta' = 0$, but $p,\, p+\Delta'  \in \xRR$.

	This region consists of the triples of vectors of type $(p,-p,0)$. System of equations \eqref{02:011} in this region takes the form
	\begin{equation} \label{05::019}
		\xA{i}{p}{0}\,\xA{j}{0}{0} - \xA{j}{p}{p}\,\xA{i}{p}{0} + p_j\,\xA{i}{p}{0} = 0.
	\end{equation}
	This equation holds identically.


	\medskip

	\textit{Region XI:} $p+\Delta' = p+\Delta+\Delta' = 0$, but $p,\, p+\Delta  \in \xRR$.

	This region consists of the triples of vectors of type $(p,0,-p)$. As for the Region X, system of equations \eqref{02:011} here holds identically.


	\medskip

	\textit{Region XII:} $p = p+\Delta = p+\Delta' = p+\Delta+\Delta' = 0$.

	This region contains a unique triple of zero vectors $(0,0,0)$. Since $\xA{i}{0}{0} = \xO$, for this unique triple, system of equations \eqref{02:011} is certainly true.


	\bigskip

	Thus, we have extracted from system of equations \eqref{02:011} the finite set of independent subsystems. These subsystems ensure that system of equations \eqref{02:011} is satisfied for any triple of vectors $(p,\Delta,\Delta')\in\mathscr{G}_0$. It is evident that the this set of independent subsystems implies that system of equations \eqref{02:011} is satisfied for triples of vectors $(p,\Delta,\Delta')\notin\mathscr{G}_0$ as well. Indeed, every triple of vectors $(p,\Delta,\Delta')\in\mathscr{Q} = (\xR\times\xR\times\xR) \setminus \mathscr{G}_0$ is $\xMclass$-related to some triples belonging to $\mathscr{G}_0$. Thus, the fulfillment of system of equations \eqref{02:011} follows from the Consequence \ref{05::010}. Thus, the extracted set of independent subsystems of equations \eqref{02:011} ensures that the system of equations \eqref{02:011} holds in the whole space $\xR\times\xR\times\xR$.


\subsection{Summary of the independent conditions for the structure matrices} \label{Sec05-3}

	In this section we have considered the system of functional equations \eqref{02:011} and extracted a finite set of independent equations from it. These equations should be satisfied for some triples of vectors $(p,\Delta,\Delta')$ (and all the pairs of indices $(i,j)$). This entails the fulfillment of system of equations \eqref{02:011} in the whole space $\xR\times\xR\times\xR$. The list of independent functional equations \eqref{02:011} is provided here.

	\begin{itemize}
		\item for $d > 3$ --- eq. \eqref{02:011} for an arbitrarily chosen triple $(p,\Delta,\Delta')$ of linearly independent vectors such that all four vectors $p,\, p+\Delta,\, p+\Delta',\, p+\Delta+\Delta' \in \xRR$; 
		\noindent{}for $d = 3$ --- eqs. \eqref{02:011} for two arbitrarily chosen triples, a ``left'' one and a ``right'' one, restricted by the same requirement;
		\item eq. \eqref{05::013} for arbitrarily chosen linearly independent vectors $\Delta$ and $\Delta'$ (assuming that $\Delta,\, \Delta',\, \Delta+\Delta' \in \xRR$);
		\item eq. \eqref{05::014} for arbitrarily chosen linearly independent vectors $p$ and $\Delta'$ (assuming that $p,\, \Delta',\, p+\Delta' \in \xRR$);
		\item eq. \eqref{05::015} for arbitrarily chosen linearly independent vectors $\Delta$ and $\Delta'$ 	(assuming that $-\Delta,\, -\Delta',\, -\Delta-\Delta' \in \xRR$);
		\item eq. \eqref{05::017} for an arbitrarily chosen nonzero vector $\Delta \in \xRR$;
		\item eq. \eqref{05::018} for an arbitrarily chosen nonzero vector $p \in \xRR$.
	\end{itemize}
	Adding to these equations 
	\begin{itemize}
		\item conditions \eqref{restri-0002} for all $m\in\{1,\,2,\,\ldots,\,d\}$ and $[\mu] = [2],\,[3],\,[5]$, 
		\item conditions \eqref{restri-0007}, \eqref{restri-0008}, \eqref{restri-0006} for all 	$k\in\{1,\,2,\,\ldots,\,d\}$,
		\item conditions \eqref{restri-0019} for all $n\in\{1,\,2,\,\ldots,\,d\}$ and for an arbitrary path $\beta$ defined according to \eqref{restri-0018.2},
	\end{itemize}
	we obtain the total system of independent equations for the structure matrices. This system of equations is needed to find the matrices $\xAA[2]_i$, $\xAA[3]_i$ and $\xAA[5]_i$, $i\in\{1,\,2,\,\ldots,\,d\}$, and, consequently, construct the structure matrices $\xA{i}{p}{q}$ in the $\xC$-basis.


\section{Conclusion} \label{Sec06}

	In this paper we proposed an approach for constructing ordinary representations of the algebra of vector fields $\xdiff$ that is the Lie algebra of the group $\xDiff$ (the definition and main properties of the ordinary representations are given in Section \ref{Sec02}). An ordinary representation is completely defined by the so-called structure matrices $\xA{i}{p}{q}$ of size $\xm\times\xm$ that are numbered with the index $i\in\{1,2,\ldots,d\}$ and depend on two vectors $p,q\in\xR$ (here $\xm$ is the multiplicity of the representation). These matrices satisfy a system of non-linear functional equations \eqref{02:011} and additional conditions \eqref{02:010b}. So, determing the structure matrices is the essence of the problem of constructing ordinary representations of the algebra $\xdiff$.

	A final solution to this problem was not obtained. But we managed to reduce it to a much simpler problem of finding a finite number of matrices satisfying a finite set of conditions. Such a problem can be solved using standard methods, analytical (perhaps in some special cases) or numerical.
	
	\bigskip
	
	For this purpose, we selected from the algebra $\xdiff$ the subalgebra $\xgl$ and, based on it,  
	introduced a group $\xLL$ of transformations of the representation space $\xV$. This group is a representation of the double covering group $\widetilde{\mathrm{GL}}{}^+(d,\mathbb{R})$.
	This group consists of operators $\xTTT$ defined on the set of homotopy classes of paths $\gamma\subset\xGL*$ with the initial point $\xe$ (see \eqref{03:008}). 
	For $d \geq 3$ the fundamental group $\pi_1(\xGL*)\cong\mathbb{Z}_2$, so for every matrix $\xM\in\xGL*$ there exist two nonhomotopic paths $\gamma$ and $\gamma'$ for which this matrix is a terminal point. Consequently, for every matrix $\xM\in\xGL*$ there exist two different homotopy classes $[\gamma]$ and $[\gamma']$ of paths for which this matrix is the terminal point. If the operators $\xTTT$ and $\xTTT[\gamma'][\xM]$ coincide, then $\xLL\cong\xGL*$, and otherwise $\xLL \cong \widetilde{\mathrm{GL}}{}^+(d,\mathbb{R})$. Which of these two variants is implemented depends on how the algebra $\xgl$ acts on the representation space $\xV$. The group properties of operators $\xTTT$ are given by eqs. \eqref{03-grL-1b}, \eqref{03-grL-2b}, \eqref{03-grL-3b}.
	
	The action of operators $\xTTT$ on the basis vectors $\xv{e}_{p\alpha}$ of the representation space $\xV$ is given by matrices $\xKKK(p)$ --- see formula \eqref{3.16_1/2}. The properties of the matrices $\xKKK(p)$ were obtained (see eqs. \eqref{03:2:022a}, \eqref{03:2:022b}, \eqref{03:2:022c}). 
	
	The method for constructing the matrices $\xK^{[\gamma]}_\xM(p)$ was established. It was shown that the matrices $\xKKK(p)$ for $p\neq 0$ can be obtained as the solution of the equation \eqref{03:2:061} with the addition condition \eqref{03:2:061+1}, taken at the terminal point $t=1$. To obtain the matrices $\xKKK(0)$, equation \eqref{03:3e5-2} with the additional condition \eqref{03:3e5-11} should be used. The matrices $\xB_i^j(p)$ and $\hat{\mathcal{B}}_i^j$ in these equations define the action of the algebra $\xgl$ (more precisely, of the operators $\xI_i^j$) on the representation space $\xV$ (see eqs. \eqref{03:2:049} and \eqref{03:02:077-43}). 
	
	The transformations of the space $\xV$ by the operators $\xTTT$ were used to derive new relations between the structure matrices. We found that the structure matrices $\xA{i}{p}{q}$ with different values of arguments $p$, $q$ belonging to the same $\xMclass[2]$-class 
	are related to each other via the matrices $\xKKK(p)$ --- see eq. \eqref{04:008a}. Due to this, it is possible to express all the structure matrices of each $\xMclass$-class 
	in terms of $d$ matrices $\xA{i}{p_\ast^{[\mu]}}{q_\ast^{[\mu]}} = \xAA^{[\mu]}_i$ of the same $\xMclass$-class --- see eq. \eqref{04:009}. Here $[\mu]$ denotes $\xMclass$-class, and the pair of vectors $(p_\ast^{[\mu]},q_\ast^{[\mu]})$ belong to the corresponding $\xMclass[2]$-class. 
	($\xMclass[2]$-classes and $\xMclass$-classes are introduced in Subsections \ref{Sec04-1} and \ref{Sec04-2} respectively.) 
	
	Thus, instead of determining all the structure matrices $\bigl\{\xA{i}{p}{q}\bigr\}_{i\in\{1,\,2,\,\ldots,\,d\}}^{p,q\in\xR}$, it is required to find $d$ matrices $\xAA^{[\mu]}_i$ for every $\xMclass$-class $\xMclass[][\mu]$ only.
	
	However, the number of $\xMclass$-classes $\xMclass[][4_a]$ is infinite, so, the number of matrices $\xAA^{[\mu]}_i$ to be determined is also infinite. This difficulty can be overcome due to the continuity properties of the structure matrices --- see Propositions \ref{04-3:000} and \ref{04-3:001}. Due to these propositions, the matrices $\xAA^{[4_a]}_i$ for all the $\xMclass$-classes $\xMclass[][4_a]$ can be expressed in terms of matrices $\xAA^{[5]}_i$ for the $\xMclass$-classes $\xMclass[][5]$ --- see Subsection \ref{Sec04-4} and formula \eqref{04:009a}. Thus, there exist only $3d$ independent matrices $\xAA^{[2]}_i$, $\xAA^{[3]}_i$ and $\xAA^{[5]}_i$, $i\in\{1,\,2,\,\ldots,\,d\}$ that are to be defined. 
	
	The matrices $\xAA^{[\mu]}_i$ should be selected such that the structure matrices defined by formula \eqref{04:009} (R1) do not depend on the choice of path $\gamma$ that satisfies property \eqref{04:009b}, (R2) possess the property \eqref{02:010b}, (R3) satisfy the system of functional equations \eqref{02:011}.
	The constraints for the matrices $\xAA^{[\mu]}_i$ which follow from first two requirements (R1) and (R2) are obtained in Subsection \ref{Sec04-5}. The first requirement was reduced to the eqs. \eqref{restri-0002} and \eqref{restri-0007} --- \eqref{restri-0006}. The second requirement, according to Proposition \ref{restri-0018}, reduces to equality \eqref{restri-0019}, where $\bar{p}$ and the path $\beta$ are chosen arbitrarily (within the constraints specified in Proposition \ref{restri-0018}).
	
	The third requirement (R3) is considered in Section \ref{Sec05}. In this section, using the relation \eqref{04:008a} for the structure matrices, we derived the relations between the functional equations of system \eqref{02:011}. We found that all the subsystems of equations \eqref{02:011}, for which the triples of vectors $(p,\Delta,\Delta')$ belong to the same $\xMclass[3]$-class, are equivalent --- see Proposition \ref{05::004} and Consequence \ref{05::010} (each subsystem includes $d^2$ equations with the fixed vectors $p,\,\Delta,\,\Delta'$ and all the pairs of indices $(i,\,j)$). Therefore, for each $\xMclass[3]$-class of triples of vectors $(p,\Delta,\Delta')$ only one independent subsystem of equations \eqref{02:011} exists. But despite this, the number of equations remains infinite, since the number of $\xMclass[3]$-classes is infinite. The solution of this problem was proposed by taking into account the continuity propertiers of the structure matrices. Based on this, we proved that the fulfillment of system of equations \eqref{02:011} for one triple of vectors $(p,\Delta,\Delta')$ can lead to the fulfillment of this system for all the triples of several different $\xMclass[3]$-classes (see Proposition \ref{05::011+2}). Thus, we classified the regions of continuity of equations in system \eqref{02:011} (see Subsection \ref{Sec05-2}) and extracted a finite number of independent equations.

	Finally, we provided a total list of all the independent conditions to which the structure matrices must satisfy --- see Subsection \ref{Sec05-3}. Besides the independent equations from system \eqref{02:011}, this list includes the equalities \eqref{restri-0002}, \eqref{restri-0007} --- \eqref{restri-0006} and
	\eqref{restri-0019}. Thus, we obtained a finite system of conditions for a finite number of matrices $\xAA^{[\mu]}_i$.

	\bigskip

	Of course, we are aware that, in general, it is a rather difficult problem to find out which representations of algebra $\xdiff$ can be lifted to groups. This issue requires a special research, and we do not discuss it in the present paper.


\begin{appendices}

\section{Proof of the existence of a $\xC$-basis} \label{Sec-B}
	
	In this appendix we present the proof for Proposition \ref{02:020}.
	
	\bigskip
	
	1. Let us multiply eq. \eqref{02:013} by 
	$\xij{\xU}{i}{i'}\xij{\xU}{j}{j'}\xij{\xU^{-1}}{m'}{m}\xij{\xU^{-1}}{n'}{n}$
	and sum by indices $i, j, m, n$. 
	Introducing the notations $\bar{p}_{i'}$ and $\hat{\bar{B}}_{i'}^{m'}(p)$ as in Proposition \ref{02:020} and taking into account that 
	$\displaystyle \xdd{}{\bar{p}_{n'}} = \xij{\xU^{-1}}{n'}{n} \xdd{}{p_n}$, we obtain
	\begin{equation} \label{B:001}
		\bar{p}_{j'}\,\xdd{\hat{\bar{B}}_{i'}^{m'}}{\bar{p}_{n'}}(p) -
		\bar{p}_{i'}\,\xdd{\hat{\bar{B}}_{j'}^{n'}}{\bar{p}_{m'}}(p) =
		\delta_{i'}^{n'}\,\hat{\bar{B}}_{j'}^{m'}(p) - 
		\delta_{j'}^{m'}\,\hat{\bar{B}}_{i'}^{n'}(p)
		+ \xcomm{ \hat{\bar{B}}_{i'}^{m'}(p) }{ \hat{\bar{B}}_{j'}^{n'}(p) }.
	\end{equation}
	This equation formally coincides with \eqref{02:013}.
	
	\bigskip
	
	2. Let us write \eqref{B:001} for $i' = j' = d$. Deviding \eqref{B:001} by $\bar{p}_d^2$, after some transformations we get
	
	\begin{equation} \label{B:002}
		\xdd{}{\bar{p}_{n'}} \frac{ \hat{\bar{B}}_d^{m'}(p) }{ \bar{p}_d } 
		- \xdd{}{\bar{p}_{m'}} \frac{ \hat{\bar{B}}_d^{n'}(p) }{ \bar{p}_d } = 
		\xcomm{ \frac{ \hat{\bar{B}}_d^{m'}(p) }{ \bar{p}_d } }
		{ \frac{ \hat{\bar{B}}_d^{n'}(p) }{ \bar{p}_d } }.
	\end{equation}
	
	The general solution for this equation is
	
	\begin{equation} \label{B:003}
		\hat{\bar{B}}_d^{k'}(p) = \bar{p}_d\, \xS^{-1}(p)\, \xdd{\xS}{\bar{p}_{k'}}(p).
	\end{equation}
	
	The matrix $\xS(p)$ is the transition matrix to the basis for which $\hat{\bar{B}}_d^{k'}(p) = \xO$ for all $k'$ (this can be verified by substituting \eqref{B:003} to \eqref{02:016}). This basis is the $\xC$-basis. This basis will be used for further discussion in this appendix.		
	
	\bigskip
	
	3. Let us take eq. \eqref{B:001} for $j' = d$, $~i'\neq d$ and arbitrary $m'$ and $n'$. Within the $\xC$-basis, $\hat{\bar{B}}_d^{k'}(p) = \xO$ for all $k'$. Thus, eq. \eqref{B:001} takes the form
	\begin{equation} \label{B:004}
		\bar{p}_d\,\xdd{ \hat{\bar{B}}_{i'}^{m'} }{ \bar{p}_{n'} } =
		- \delta_d^{m'}\,\hat{\bar{B}}_{i'}^{n'}.
	\end{equation}
	For $m'\neq d$ we get $\displaystyle \xdd{ \hat{\bar{B}}_{i'}^{m'} }{ \bar{p}_{n'} } = \xO$ for all $n'$. This implies that for $i',m'\neq d$, $~\hat{\bar{B}}_{i'}^{m'} = \mathrm{const} = \xC_{i'}^{m'}$. This proves eq. \eqref{02:022b}. 
	
	\bigskip
	
	4. For $m'= d$ it is convenient to split eq. \eqref{B:004} into two equations:
	\begin{equation} \label{B:005}
		\bar{p}_d\, \xdd{ \hat{\bar{B}}_{i'}^d }{ \bar{p}_{n'} }(p) = -\xC_{i'}^{n'}
		\quad \text{for} \quad n'\neq d,
	\end{equation}
	\begin{equation} \label{B:006}
		\bar{p}_d\, \xdd{ \hat{\bar{B}}_{i'}^d }{ \bar{p}_d }(p) = -\hat{\bar{B}}_{i'}^d(p).
	\end{equation}
	Eq. \eqref{02:022c} is the general solution for these two equations. This completes the proof of Proposition \ref{02:020}.
	
	
	\bigskip
	
	Let us supplement formulae \eqref{02:022b} and \eqref{02:022c} with commutation relations for matrices $\xC_{i'}^{j'}$ and $\xC_{i'}$, $~i',j' = 1, 2, \ldots, d-1$:
	\begin{alignat}{2} \label{B:007a} 
		& \displaystyle \xcomm{ \xC_{i'}^{m'} }{ \xC_{j'}^{n'} } & \, & \displaystyle = 
		\delta_{j'}^{m'}\, \xC_{i'}^{n'} - \delta_{i'}^{n'}\, \xC_{j'}^{m'},
		\vspace{10pt} \\ \label{B:007b}
		& \displaystyle \xcomm{ \xC_{i'} }{ \xC_{j'}^{n'} } & \, & \displaystyle = - \delta_{i'}^{n'}\, \xC_{j'},
		\vspace{10pt} \\ \label{B:007c}
		& \displaystyle \xcomm{ \xC_{i'} }{ \xC_{j'} } & \, & \displaystyle = \xO.
	\end{alignat}
	These commutation relations can be simply derived by substituting \eqref{02:022b} and \eqref{02:022c} to \eqref{B:001} (we don't provide the proof here since it is trivial). They are not used in this paper, but they are needed for constructing matrices $\xC_{i'}^{j'}$ and $\xC_{i'}$.


\section{Some properties of linear operators and matrices} \label{Sec-A}

	\begin{proposition} \label{A:100}
		Let $\mathbf{A}(\xi)$ be an invertible operator on some linear space depending on a parameter $\xi$ (real or complex) and differentiable by $\xi$. Then
		\begin{equation} \label{A:101}
			\frac{d\mathbf{A}^{-1}}{d\xi}(\xi) = - \mathbf{A}^{-1}(\xi)\, \frac{d\mathbf{A}}{d\xi}(\xi)\, \mathbf{A}^{-1}(\xi).
		\end{equation}
	\end{proposition}
	%
	%
	\begin{proof}
		Let us start from the trivial equality $\mathbf{A}(\xi)\,\mathbf{A}^{-1}(\xi) = \mathrm{id}$ and differentiate the both sides by $\xi$:
		\begin{equation} \label{A:102}
			\frac{d\mathbf{A}}{d\xi}(\xi)\, \mathbf{A}^{-1}(\xi)
			+ \mathbf{A}(\xi)\,\frac{d\mathbf{A}^{-1}}{d\xi}(\xi) = 0.
		\end{equation}
		This equation is equivalent to \eqref{A:101}.
	\end{proof}
	
	
	\begin{proposition} \label{A:001}
		\begin{equation} \label{A:002}
			\xdd{\xij{\xM^{-1}}{m}{n}}{\xij{\xM\,}{i}{j}} = - \xij{\xM^{-1}}{m}{i}\, \xij{\xM^{-1}}{j}{n}.
		\end{equation}
	\end{proposition}
	%
	%
	\begin{proof}
		We start with the obvious equality
		\begin{equation} \label{A:003}
			\xij{\xM^{-1}}{m}{k}\, \xij{\xM\,}{k}{l} = \delta^m_l.
		\end{equation}
		Then,
		\begin{equation} \label{A:004}
			\xdd{}{\xij{\xM\,}{i}{j}}\, \xij{\xM^{-1}}{m}{k}\, \xij{\xM\,}{k}{l} = 
			\xdd{\xij{\xM^{-1}}{m}{k}}{\xij{\xM\,}{i}{j}}\, \xij{\xM\,}{k}{l} +
			\xij{\xM^{-1}}{m}{k}\, \xdd{\xij{\xM\,}{k}{l}}{\xij{\xM\,}{i}{j}} = \xo.
		\end{equation}
		Since $\displaystyle \xdd{\xij{\xM_{\,}}{k}{l}}{\xij{\xM_{\,}}{i}{j}} = \delta_i^k\,\delta^j_l$,
		\begin{equation} \label{A:005}
			\xdd{\xij{\xM^{-1}}{m}{k}}{\xij{\xM\,}{i}{j}}\, \xij{\xM\,}{k}{l} = 
			- \xij{\xM^{-1}}{m}{i}\, \delta^j_l.
		\end{equation}
		Multiplying both sides by $\xij{\xM^{-1}}{l}{n}$ and taking into account that 
		$\displaystyle \xij{\xM\,}{k}{l}\, \xij{\xM^{-1}}{l}{n} = \delta^k_n$, we obtain \eqref{A:002}. 
	\end{proof}
	
	
	\begin{proposition} \label{A:006}
		For an invertible matrix $\xM$
		\begin{equation} \label{A:007}
			\xdd{\det\xM}{\xij{\xM\,}{i}{j}} = \det\xM\; \xij{\xM^{-1}}{j}{i}.
		\end{equation}
	\end{proposition}
	%
	%
	\begin{proof}
		Consider a matrix $\xMF(\xi)$ depending on a parameter $\xi$ (no matter real or complex):
		\begin{equation} \label{A:008}
			\xMF(\xi) = \xM\,e^{\xi \xMD},
		\end{equation}
		where $\xMD$ is an arbitrary matrix. Then, 
		\begin{equation} \label{A:009}
			\det \xMF(\xi) = \det\xM\,e^{\xi \xtr\xMD}.
		\end{equation}
		This leads to the formula
		\begin{equation} \label{A:010}
			\frac{d}{d\xi}\det \xMF(\xi) = \det \xMF(\xi)\; \xtr\xMD.
		\end{equation}
		On the other hand,
		\begin{equation} \label{A:011}
			\frac{d}{d\xi}\det\xMF(\xi) = \xdd{\det\xMF(\xi)}{ \xij{\xMF(\xi)}{l}{j} } \; \frac{d}{d\xi}\xij{\xMF(\xi)}{l}{j} = \xdd{\det\xMF(\xi)}{ \xij{\xMF(\xi)}{l}{j} } \; \xij{\xMF(\xi)}{l}{k} \, \xij{\xMD}{k}{j}.
		\end{equation}
		Equating \eqref{A:011} to \eqref{A:010}, we get 
		\begin{equation} \label{A:012}
			\xdd{\det\xMF(\xi)}{ \xij{\xMF(\xi)}{l}{j} } \; \xij{\xMF(\xi)}{l}{k} \, \xij{\xMD}{k}{j}
			= \det \xMF(\xi)\; \xtr\xMD.
		\end{equation}
		For $\xi = 0$ this equality takes the form
		\begin{equation} \label{A:013}
			\xdd{\det\xM}{ \xij{\xM\,}{l}{j} } \; \xij{\xM\,}{l}{k} \, \xij{\xMD}{k}{j}
			= \det \xM\; \xtr\xMD = \det \xM\; \delta_k^j\, \xij{\xMD}{k}{j}.
		\end{equation}
		Since this equality should be correct for an arbitrary matrix $\xMD$, it follows that
		\begin{equation} \label{A:014}
			\xdd{\det\xM}{ \xij{\xM\,}{l}{j} } \; \xij{\xM\,}{l}{k}	= \det \xM\; \delta_k^j.
		\end{equation}
		Multiplying both sides of this equation by $\xij{\xM^{-1}}{k}{i}$ and summating over indices $k$ and $l$, we obtain eq. \eqref{A:007}.
	\end{proof}


\section{Operators on the representation space} \label{Sec-Z}
	
	In this article, we frequently meet products of several operators acting on a vector in the representation space. Therefore, it is convenient to present this operation in a general form to avoid repeatedly performing the same calculations.
	
	Let $\breve{\mathbf{F}}$, $\breve{\mathbf{G}}$ and $\breve{\mathbf{H}}$ be three operators acting on the representation space $\xV$ according to the following rule:
	\begin{equation} \label{SecZ:001}
		\begin{array}{c} \displaystyle
			\breve{\mathbf{F}}\, \xv{e}_{p\alpha} = \sum\limits_{\beta=1}^\xm
			\xxij(\hat{U}(p))_\alpha^\beta\, \xv{e}_{f(p)\,\beta}, 
		\vspace{10pt} \\ \displaystyle
			\breve{\mathbf{G}}\, \xv{e}_{p\alpha} = \sum\limits_{\beta=1}^\xm
			\xxij(\hat{V}(p))_\alpha^\beta\, \xv{e}_{g(p)\,\beta},
		\vspace{10pt} \\ \displaystyle
			\breve{\mathbf{H}}\, \xv{e}_{p\alpha} = \sum\limits_{\beta=1}^\xm
			\xxij(\hat{W}(p))_\alpha^\beta\, \xv{e}_{h(p)\,\beta}. 
		\end{array}	
	\end{equation}
	where $\hat{U}(p)$, $\hat{V}(p)$ and $\hat{W}(p)$ are the matrices of size $\xm\times\xm$, and $f(p)$, $g(p)$ and $h(p)$ are some functions, $f(p), g(p), h(p): \; \xR \to \xR$
	\footnote{For example, if $\breve{\mathbf{F}} = \xI_i(\Delta)$, then $\hat{U}(p) = \xA{i}{p}{p+\Delta}$ and $f(p) = p + \Delta$.}.
		
	Let $\xv{e}_p$ be a column composed of vectros $\xv{e}_{p\alpha}$ with a fixed $p$ and all $\alpha = 1,\,2,\,\ldots,\,\xm$ (as in \eqref{02:009a}). Then, formulae \eqref{SecZ:001} can be written shorter:
	\begin{equation} \label{SecZ:002}
		\breve{\mathbf{F}}\, \xv{e}_p = \hat{U}(p)\, \xv{e}_{f(p)},
		\quad
		\breve{\mathbf{G}}\, \xv{e}_p = \hat{V}(p)\, \xv{e}_{g(p)},
		\quad
		\breve{\mathbf{H}}\, \xv{e}_p = \hat{W}(p)\, \xv{e}_{h(p)}.
	\end{equation}
	
	
	\begin{proposition} \label{SecZ:003}
		If $\breve{\mathbf{H}} = \breve{\mathbf{G}} \breve{\mathbf{F}}$, then
		\begin{equation} \label{SecZ:0031}
			h(p) = g\bigl(f(p)\bigr) \quad \text{and} \quad \hat{W}(p) = \hat{U}(p)\,\hat{V}\bigl(f(p)\bigr).
		\end{equation}
	\end{proposition}
	%
	%
	\begin{proof}
		\begin{equation} \label{SecZ:005}
			\begin{array}{c} \displaystyle
				\breve{\mathbf{H}}\, \xv{e}_{p\alpha} = 
				\breve{\mathbf{G}}\, \breve{\mathbf{F}}\, \xv{e}_{p\alpha} = 
				\breve{\mathbf{G}}\, \sum\limits_{\beta=1}^\xm 
				\xxij(\hat{U}(p))_\alpha^\beta\, \xv{e}_{f(p),\,\beta} =  
			\vspace{10pt} \\ \displaystyle
				= \bigl[ \text{Due to the linearity of the operator } \breve{\mathbf{G}} \bigr] = 
			\vspace{10pt} \\ \displaystyle =
				\sum\limits_{\beta=1}^\xm \xxij(\hat{U}(p))_\alpha^\beta\, 
				\breve{\mathbf{G}}\, \xv{e}_{f(p)\,\beta} =
				\sum\limits_{\beta=1}^\xm \xxij(\hat{U}(p))_\alpha^\beta\,
				\sum\limits_{\gamma=1}^\xm \xxij[\hat{V}\bigl(f(p)\bigr)]_\beta^\gamma\,
				\xv{e}_{g(f(p)),\,\gamma} =
			\vspace{10pt} \\ \displaystyle =
				\sum\limits_{\gamma=1}^\xm \left\{ 
				\sum\limits_{\beta=1}^\xm \xxij(\hat{U}(p))_\alpha^\beta\,
				\xxij[\hat{V}\bigl(f(p)\bigr)]_\beta^\gamma \right\} \xv{e}_{g(f(p)),\,\gamma} =
				\sum\limits_{\gamma=1}^\xm 
				\xxij[\hat{U}(p)\hat{V}\bigl(f(p)\bigr)]_\alpha^\gamma \xv{e}_{g(f(p)),\,\gamma}.
			\end{array}	
		\end{equation}
		Comparing this expression with the third of formulae \eqref{SecZ:001} and taking into account the linear independence of vectors $\xv{e}_{p\alpha}$, we obtain \eqref{SecZ:0031}.
	\end{proof}
	
\end{appendices}


\section*{Declarations}

	\indent

	\textbf{Conflict of Interest} ~The author declares that he has no conflict of interest.

	\smallskip

	\textbf{Data availability} ~Data sharing not applicable to this article as no datasets were generated or analysed during the current study.

	\printbibliography

\end{document}